\documentclass[10pt]{article}
\usepackage[a4paper,left=2.2cm,right=2.2cm]{geometry}
\usepackage{graphicx} 

\usepackage{lipsum}

\newcommand{\surrogate}{morphology-to-function surrogate}
\newcommand{\Surrogate}{Morphology-to-function surrogate} 

\usepackage[sort]{cite}
\usepackage{authblk}
\usepackage{amsmath}
\usepackage{amssymb}  
\usepackage{hyperref}
\usepackage{comment}
\hypersetup{colorlinks=true, linkcolor=blue, filecolor=magenta, urlcolor=cyan, citecolor=red}
\usepackage{cleveref}
\usepackage[textwidth=1.7cm]{todonotes}
\usepackage[labelformat=simple]{subfig}
\usepackage{listings}
\usepackage{placeins}
\usepackage{lastpage}

\usepackage{multirow}
\usepackage[table, dvipsnames]{xcolor}
\usepackage{booktabs, nicematrix}
\definecolor{tabshade}{gray}{0.93}
\NiceMatrixOptions{
  custom-line = {command = faintline, ccommand = faintcline, tikz = {draw=black!50, line width=0.7pt, line cap=round, dash pattern=on 0pt off 1.5pt}, total-width = 0pt}, 
  custom-line = {command = grayline, ccommand = graycline, tikz = { draw=gray!60, line width=0.3pt }, total-width = 0pt }
}
\AddToHook{env/NiceTabular/begin}{\small}
\usepackage{tabularx}
\usepackage{etoolbox}
\newcolumntype{d}{S[ table-format=3.1, round-mode=places, round-precision=1 ]}
\usepackage[inline]{enumitem}

\usepackage{soul}
\usepackage[european,cute inductors]{circuitikz}
\usetikzlibrary{positioning,calc,tikzmark,arrows.meta}
\usetikzlibrary{shapes.multipart}
\usetikzlibrary{spy}
\usepackage{overpic}
\usepackage{fontawesome}
\usepackage{pifont}
\usepackage{makecell}

\usepackage[normalem]{ulem}            

\usepackage{array}
\usepackage{mathtools}
\usepackage{amsfonts}
\usepackage{siunitx}
\usepackage[per-mode=symbol, inter-unit-product=\times, separate-uncertainty=true, print-unity-mantissa=true, table-alignment-mode=none, table-alignment=right, 
            text-series-to-math=true, propagate-math-font = true, mode=text, detect-weight=true]{siunitx}
\DeclareSIUnit\mmHg{mmHg}
\usepackage[algoruled]{algorithm2e}
\SetKw{KwProc}{Procedure:}
\SetKw{KwRequired}{Required: }
\SetKw{KwEnsured}{Ensured: }
\newlength{\algtri}
\newcommand{\algsub}{$\triangleright$\ }
\SetCommentSty{textnormal}  
\SetKwComment{Comment}{$\triangleright$\ }{} 
\usepackage{afterpage}
\usepackage{bm}
\usepackage{physics}
\everymath{\displaystyle}
\def\R{\mathbb{R}}
\def\nssm{N_\mathrm{SSM}}

\def\nhc{N_\mathrm{h}^\mathrm{c}}
\def\nh{N_\mathrm{h}}
\def\nt{N_\mathrm{t}}
\def\np{N_\mathrm{p}}
\def\ns{N_\mathrm{s}}
\def\nf{N_\mathrm{f}}
\def\nphi{N_\mathrm{\phi}}
\def\matsnap{\bm{\mathrm{S}}}
\def\matpod{\bm{\mathrm{B}}}

\def\tact{\mathrm{LAT}}
\def\tactapprox{\widetilde{\tact}}
\def\emo{\bm h}
\def\emoapprox{\widetilde{\emo}}
\def\displ{\bm u}
\def\displapprox{\widetilde{\displ}}
\def\flstm{\mathcal{F}_{\emo}}

\def\param{\boldsymbol{\mu}}
\def\mutest{\widetilde{\param}}
\def\testM{\mathrm{LV}_{\mathrm{M}}}
\def\testF{\mathrm{LV}_{\mathrm{F}}}

\def\mutestM{\param_{\mathrm{M}}}
\def\mutestF{\param_{\mathrm{F}}}

\def\lduerel{L_2^{\mathrm{rel}}}
\def\linf{L_\infty}
\def\ldue{L_2}
\def\umax{u_{\mathrm{max}}}
\def\tat{\mathrm{TAT}}
\newcommand{\eabs}{e^{\mathrm{abs}}}
\newcommand{\erel}{e^{\mathrm{rel}}}

\newcommand{\transp}[1]{#1^\intercal}

\definecolor{pinkELEM}{HTML}{ff214f}
\definecolor{blueELEM}{HTML}{4d77ff}
\definecolor{grayELEM}{HTML}{6e7280}
\definecolor{blackELEM}{HTML}{101833}

\title{Fast electromechanical surrogates reveal how ventricular morphology shapes cardiac function}

\author[1]{Caterina Balzotti}
\author[1]{Pau Bertran-Trulls}
\author[1]{José María Pozo}
\author[1]{Yago Trias-Vila}
\author[1]{Dimitrios Lialios}
\author[1,2]{Pablo Gonzalez-Martin}
\author[3]{Francesc Carreras}
\author[1,4]{Mariano Vázquez}
\author[1]{Alberto Zingaro}

\affil[1]{\small{ELEM Biotech S.L., Pier 07, Via Laietana, 26, Barcelona, 08003, Spain}}
\affil[2]{\small{Physense, Universitat Pompeu Fabra, Tànger, 122-140, Barcelona, 08018, Spain}}
\affil[3]{\small{Cardiac Imaging Unit, Hospital de la Santa Creu i Sant Pau; Clínica Creu Blanca; CIBER-CV, Barcelona, Spain}}
\affil[4]{\small{Barcelona Supercomputing Center, Plaça d'Eusebi G\"uell, 1-3, Barcelona, 08034, Spain}}

\begin{document}

\allowdisplaybreaks

\maketitle

\begin{abstract}
Every heart has its own morphology, which conditions how it fills and ejects blood. High-fidelity electromechanical models resolve this link, but simulating a few heartbeats takes hours on hundreds of cores, making virtual population studies and model personalization challenging. We present a \surrogate{} that predicts the coupled electromechanical and hemodynamic response of the left ventricle from its morphology within a second. Trained on 200 simulations of synthetic geometries from a statistical shape model of healthy ventricles, it predicts 20 hemodynamic time series, time-dependent 3D myocardial displacement and electrical activation maps, with errors around 1\% for left ventricular biomarkers and a few percent for spatial fields. On two real anatomies, field errors stem mainly from the morphological approximation, not the surrogate. A global sensitivity analysis shows ventricular size governs volumes and pressures, while cavity and myocardial volumes, measurable from clinical images, explain most of the morphology-driven variability in cardiac function.
\end{abstract}

\maketitle

\section{Introduction}
Ventricular morphology varies considerably among individuals and modulates the interplay among electrophysiology (EP), tissue mechanics and hemodynamics from which cardiac function emerges, from the cellular level to the whole organ. It affects the propagation of the electrical activation, the deformation of the myocardium and the resulting pressures and volumes \cite{rodero2021PLOS, qian2025developing, brown2026personalized}. \emph{In silico} models of cardiac electromechanics (EM) capture these mechanisms in both physiological and pathological conditions \cite{santiago2018, zingaro2024JCP, fedele2023CMAME, augustin2021CMAME, Regazzoni2022JCP, casoni2026BMM, niederer2019NRC, pico2026biatrial}, and are increasingly proposed to support clinical decisions through patient-specific predictions \cite{peirlinck2021BMM}. Accounting for anatomical variability is essential in several applications, such as sensitivity analyses \cite{gonzalez2023ventricular, minchole2019mri, rodero2021PLOS}, virtual population studies, including \emph{in silico} clinical trials, and the personalization of models to individual patients \cite{niederer2020creation, brown2026personalized, gonzalez2026electromechanical, rodero2023systematic, passini2017human, aguadosierra2024hpc}, all of which require a large number of EM simulations. However, the simulation of a single heartbeat of a single anatomy requires several hours on hundreds of cores of a high-performance computing (HPC) cluster. This motivates the development of fast approaches that approximate the EM response across different anatomies, so that these applications become computationally feasible.

Surrogate models, or emulators, address this issue by approximating the outputs of high-fidelity simulations at a fraction of their computational cost. In cardiac modeling, several groups have developed surrogates to accelerate EP, mechanics and EM simulations \cite{davies2019fast, longobardi2020predicting, strocchi2023cell, dominguezgomez2024fast, dominguez2026ai, regazzoni2022CMAME, salvador2024whole, regazzoni2024NC, fresca2020deep, fresca2021pod, pfaller2020IJNMBE, cicci2023ME, cicci2024IJNMBE, jung2022integrated}. These surrogates have enabled global sensitivity analyses (GSA), uncertainty quantification, and parameter calibrations that would be prohibitive with the full model \cite{longobardi2020predicting, regazzoni2022CMAME, jung2022integrated, strocchi2023cell, salvador2024whole, dominguezgomez2024fast, dominguez2026ai}. However, they are designed around physical parameters, such as material properties, ionic properties or circulation parameters, defined on a fixed anatomy. Including geometric variability is more challenging, since the domain itself becomes an input of the surrogate, which calls for a compact representation of the shape and a correspondence between the solutions computed on different meshes. 
In reduced order modeling, geometry has been parametrized through free-form deformation \cite{manzoni2012IJNMF}, statistical shape models (SSMs) based on principal component analysis \cite{cootes1995active, young2009computational} and, more recently, deep learning approaches, such as geometry-aware ROMs \cite{brivio2025CMAME} and neural networks conditioned on geometric landmarks \cite{regazzoni2022JBE} or on a latent shape code learned through signed distance functions \cite{park2019CVPR, zhang2025JCP}, a representation recently applied to cardiac anatomies \cite{verhulsdonk2024MIDL}. Alternatively, graph neural networks (GNNs) operate directly on the computational mesh, without an explicit shape parametrization \cite{pfaff2021ICLR}.

In cardiac modeling, only a limited number of studies have incorporated anatomical variability into surrogate modeling frameworks. Rodero et al.~investigated the influence of anatomical variability on cardiac electromechanics and electrophysiology using SSM-based Gaussian process emulators \cite{rodero2021PLOS,rodero2023calibration}. Other studies have focused on predicting electrophysiological quantities across varying cardiac geometries \cite{martinez2026CMAME,yin2024NCS}, while geometry-aware surrogates for cardiac mechanics have been developed using physics-informed neural networks, GNNs, and generative approaches \cite{buoso2021personalising,dalton2022CMAME,shi2026JCP,carrara2026NPJ}.
Nonetheless, the anatomy-aware surrogates developed so far address EP or mechanics separately. The only work which accounts for active contraction as well was recently proposed by Fan and Roche~\cite{fan2025LV}, which however does not explicitly model EP and used a prescribed simplified active tension law. 
Yet anatomy acts on cardiac function through this coupling: the shape of the ventricle determines the sequence of electrical activation, which sets the timing of contraction and, in turn, the pressures, volumes and flows of the circulation. Studying the effect of anatomy on cardiac function, and making it affordable in applications that require many simulations, therefore calls for a surrogate that predicts activation, myocardial deformation and hemodynamics together across anatomies.

In this work, we develop a \surrogate{} that predicts the EM and hemodynamics function of the heart from the left ventricular anatomy. We build an SSM from 33 healthy LV anatomies and use it to generate a synthetic cohort of 200 geometries. On each geometry, we carry out a high-fidelity simulation with a 3D-0D EM model, in which the LV is described in 3D and coupled to a 0D closed-loop model of the other chambers and of the circulation \cite{casoni2026BMM}. All model parameters are kept fixed, so that the differences between simulations arise solely from the anatomy. Taking the SSM parameters as input, a long short-term memory (LSTM) neural network predicts 20 time-dependent hemodynamic quantities, and reduced order models (ROMs) based on proper orthogonal decomposition (POD) predict the myocardial displacement and the local activation time fields. We refer to these surrogate models collectively as the \surrogate. On unseen synthetic geometries, the hemodynamic outputs and the LV biomarkers are predicted with errors around 1\% and the spatial fields with errors of a few percent. On two real anatomies not used to build the SSM, the error of the fields is dominated by the approximation of the geometry through the SSM rather than by the surrogate. We use the surrogate to perform a GSA of the LV biomarkers, the mitral annular plane systolic excursion (MAPSE) and the total activation time (TAT) with respect to the SSM parameters. The size of the LV explains most of the variability of the volumes, pressures and stroke work, and two anatomical indices that can be measured from clinical images, the cavity and myocardial volumes, explain most of the anatomy-driven variability of all the outputs. To the best of our knowledge, this is the first surrogate of the coupled electromechanical and hemodynamic response of the heart across anatomies, predicting at the same time the electrical activation, the deformation of the myocardium and the hemodynamics of the closed-loop circulation. By reducing the cost of a heartbeat from hours on hundreds of cores to less than a second on a standard computer, it allows the effect of anatomy to be explored over large populations of hearts, as required by virtual population studies, \emph{in silico} clinical trials, uncertainty quantification and sensitivity analyses.

\section{Results}
\begin{figure}[h!]
    \centering  
    \usetikzlibrary{positioning, arrows.meta, fit, shapes.geometric, calc, backgrounds}
    \begin{tikzpicture}[node distance=0.7cm] 
        \tikzset{
            arrow/.style={-{Latex}, draw=grayELEM},
            arrow2/.style={-{Latex}, dashed, thick},
            box/.style={draw, rectangle, align=center, fill=white, sharp corners, font=\footnotesize},
            subbox/.style={draw=#1, fill=white, rectangle, minimum width=2.5cm, minimum height=1.3cm, align=center, font=\footnotesize, text width=2.2cm, sharp corners},
            subbox2/.style={draw=#1, fill=white, rectangle, minimum width=2.5cm, minimum height=1.3cm, align=center, font=\footnotesize, text width=2.2cm, sharp corners},
            subbox2 circled/.style n args={2}{subbox2={#1}, label={[anchor=north west, rectangle, draw=#1, fill=white, minimum height=8pt, minimum width=8pt, inner sep=0.8pt, xshift=-2.5pt, yshift=2.5pt,
                                            font=\scriptsize]north west:{#2}}},
            chip/.style={draw=blueELEM, fill=blueELEM!20, rounded corners=2pt, minimum width=0.55cm, minimum height=0.5cm, inner sep=1pt, font=\scriptsize},
            icon arrow/.style={draw=blueELEM, -{Latex[length=3pt, width=3pt]}},
            pics/data driven/.style={code={
                \begin{scope}[shift={(-2.05,-0.45)}]
                    \draw[draw=black, thick, fill=white] (0,0) rectangle (1.25,0.9);
                    \foreach \i/\c in {0/12, 1/24, 2/36, 3/48}
                        \fill[blueELEM!\c] ({0.06+0.15*\i},0.06) rectangle ++(0.1,0.78);
                    \node[text=grayELEM, font=\scriptsize, inner sep=0pt] at (0.8,0.45) {$\cdots$};
                    \foreach \i/\c in {0/62, 1/70}
                        \fill[blueELEM!\c] ({0.94+0.15*\i},0.06) rectangle ++(0.1,0.78);
                \end{scope}
                \draw[icon arrow] (-0.70,0) -- (-0.32,0);
                \foreach \a in {-0.45,-0.15,0.15,0.45}
                    \foreach \b in {-0.3,0,0.3}
                        \draw[very thin, draw=black!55] (-0.15,\a) -- (0.55,\b);
                \foreach \a in {-0.3,0,0.3}
                    \foreach \b in {-0.15,0.15}
                        \draw[very thin, draw=black!55] (0.55,\a) -- (1.25,\b);
                \foreach \a in {-0.45,-0.15,0.15,0.45} \draw[draw=blueELEM, fill=blueELEM] (-0.15,\a) circle[radius=0.075];
                \foreach \a in {-0.3,0,0.3} \draw[draw=blueELEM, fill=white] (0.55,\a) circle[radius=0.075];
                \foreach \a in {-0.15,0.15} \draw[draw=blueELEM, fill=blueELEM] (1.25,\a) circle[radius=0.075];
            }},
            border title/.style={fill=#1, draw=#1, font=\footnotesize\bfseries, anchor=west, xshift=0.2cm, sharp corners, text=white}
        }

        \node[subbox2 circled={blackELEM}{1}] (ssm_in) {Shape population sampling\\ $\{\widehat\Omega_h\}$};
        \node[subbox2 circled={blackELEM}{2}, below=of ssm_in] (ssm) {SSM};
        \node[subbox2 circled={blackELEM}{3}, right=of ssm] (gen) {Shape\\ generator};
        \node[subbox2 circled={blackELEM}{4}, right=of ssm_in] (ssm_out) {Synthetic cohort\\ $\{\Omega_h(\param)\}$};
        \node[subbox2 circled={blackELEM}{5}, right= of ssm_out] (snaps) {$\param$-dependent snapshots $\emo$, $\displ$, $\tact$};
        \node[subbox2 circled={blackELEM}{6}, below=of snaps] (train) {Training of surrogate models};
        \node[fit=(ssm_in) (ssm_out) (snaps) (train), inner sep=0.2cm, inner ysep=0.5cm] (train_content) {};
        \begin{scope}[on background layer]
            \node[draw=blackELEM, rectangle, inner sep=0.0cm, fit=(train_content), sharp corners, fill=blackELEM!10] (train_box) {};
        \end{scope}
        \node[border title=blackELEM, yshift=0pt](prova) at (train_box.north west) {Training: core pipeline};
        \draw[arrow, thick, draw=blackELEM] (ssm_in) -- (ssm);
        \draw[arrow, thick, draw=blackELEM] (ssm) -- (gen);
        \draw[arrow, thick, draw=blackELEM] (gen) -- (ssm_out);
        \draw[arrow, thick, draw=blackELEM] (snaps) -- (train);

        \node[subbox=pinkELEM, above=3.3cm of train_box.north] (act_m) {Mechanics};
        \node[subbox=pinkELEM, left=of act_m] (ep) {Monodomain};
        \node[subbox=pinkELEM, below=of ep, draw=pinkELEM] (ohara) {O'Hara-Rudy};
        \node[subbox=pinkELEM, right=of ohara] (exc) {Excitation contraction};
        \node[subbox=pinkELEM, right=of act_m, yshift=-1cm] (0d) {0D};
        \draw[arrow, draw=pinkELEM]([xshift=-0.1cm] ep.south) -- ([xshift=-0.1cm] ohara.north);
        \draw[arrow, draw=pinkELEM]([xshift=0.1cm] ohara.north) -- ([xshift=0.1cm] ep.south);
        \draw[arrow, draw=pinkELEM](ohara.east) -- (exc.west);
        \draw[arrow, draw=pinkELEM]([xshift=-0.1cm] exc.north) -- ([xshift=-0.1cm]act_m.south);
        \draw[arrow, draw=pinkELEM]([xshift=0.1cm] act_m.south) -- ([xshift=0.1cm]exc.north);
        \draw[arrow, draw=pinkELEM]([yshift=-0.1cm] act_m.east) -- ([yshift=-0.1cm] 0d.west);
        \draw[arrow, draw=pinkELEM]([yshift=0.1cm] 0d.west) -- ([yshift=0.1cm] act_m.east);
        \node[fit=(ep) (0d) (ohara), inner sep=0.2cm, inner ysep=0.5cm] (alya_content) {};
        \begin{scope}[on background layer]
            \node[draw=pinkELEM, rectangle, inner sep=0.0cm, fit=(alya_content), fill=pinkELEM!10] (alya_box) {};
        \end{scope}
        \node[border title=pinkELEM] at (alya_box.north west) {3D--0D EM Alya-Alamak model};

        \coordinate (surr) at ([yshift=-2.2cm] train_box.south);
        \node[subbox2=blueELEM] (approx) at (ssm |- surr) {Shape\\ projector};
        \node[draw=blueELEM, fill=white, sharp corners, minimum width=4.5cm, minimum height=2.1cm, anchor=east] (ml) at (train.east |- surr) {};
        \node[font=\footnotesize, anchor=north, yshift=-0.08cm] at (ml.north) {\Surrogate};
        \pic at ([xshift=0.36cm, yshift=-0.22cm] ml.center) {data driven};
        \node[chip] (mu) at ($(approx.east)!0.5!(ml.west)$) {$\widetilde{\param}$};
        \draw[arrow, draw=blueELEM] (approx) -- (mu);
        \draw[arrow, draw=blueELEM] (mu) -- (ml); 
        \node[fit=(approx) (ml), inner sep=0.2cm, inner ysep=0.4cm] (rom_content) {};
        \begin{scope}[on background layer]
            \node[draw=blueELEM, rectangle, inner sep=0.0cm, fit=(rom_content), sharp corners, fill=blueELEM!10] (rom_box) {};
        \end{scope}
        \node[border title=blueELEM] at (rom_box.north west) {Surrogate prediction};

        \node[box, left=1.2cm of train_box, draw=grayELEM, fill=grayELEM!20] (omega) {\textbf{Input}\\[0.1em] Shape $\Omega_h$\\[0.1em] \includegraphics[width=1.6cm]{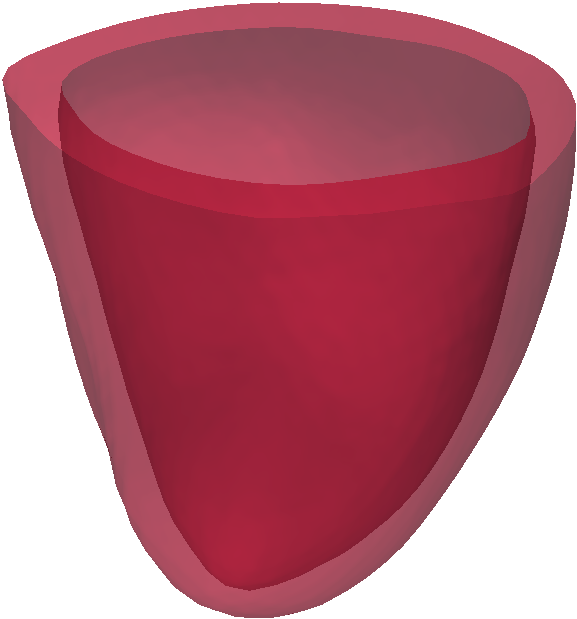}};
        \node[box, right=1.3cm of train_box, draw=grayELEM, fill=grayELEM!20] (output) {\textbf{Outputs}\\[0.1em]
                                                       $\emo(t)$\\ \includegraphics[width=2cm]{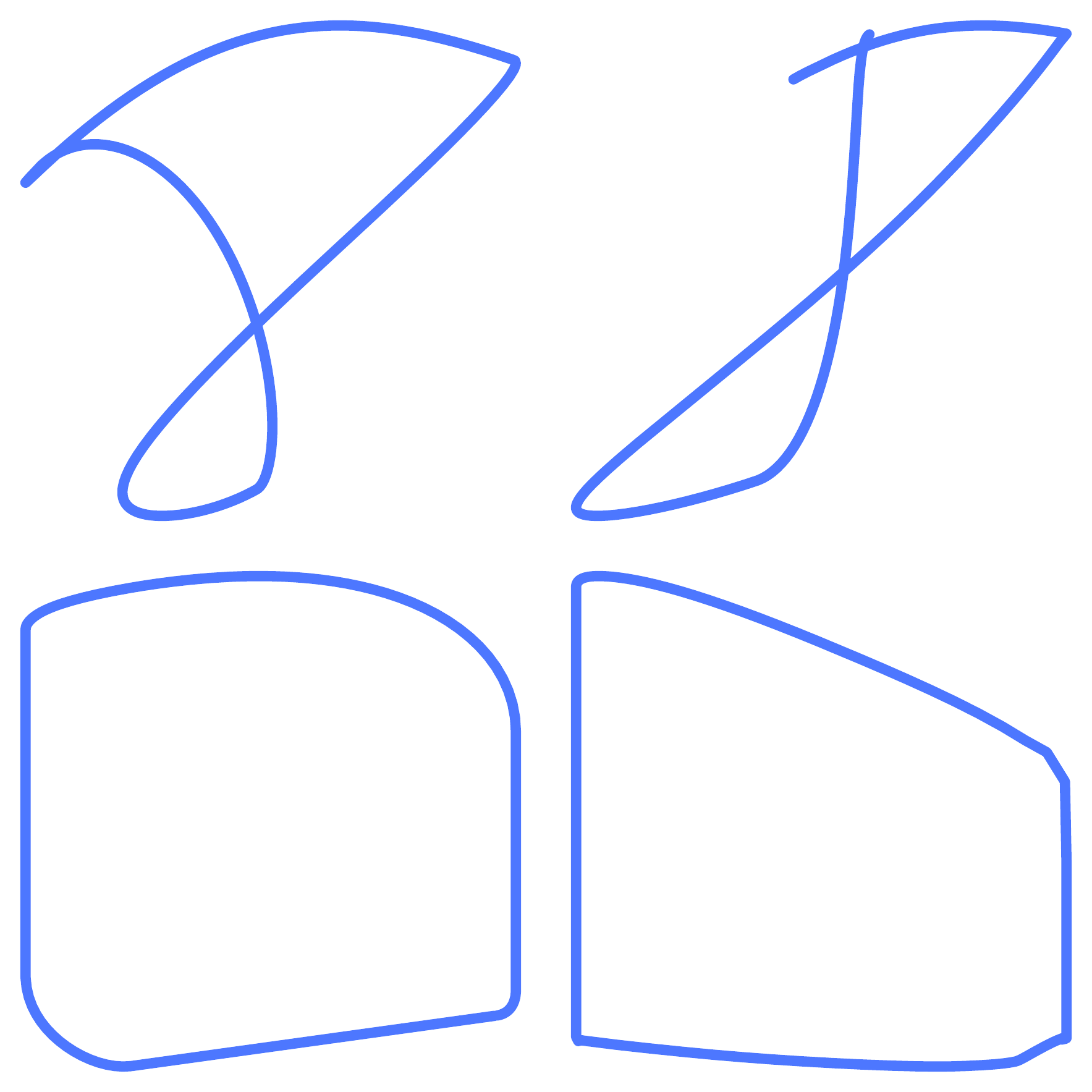}\\
                                                       $\displ(\bm x, t)$\\ \includegraphics[width=1.6cm]{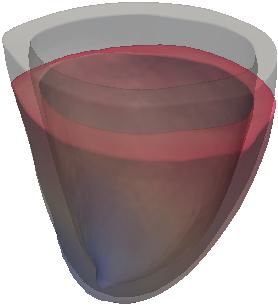} \\
                                                       $\tact(\bm x)$\\ \includegraphics[width=1.6cm]{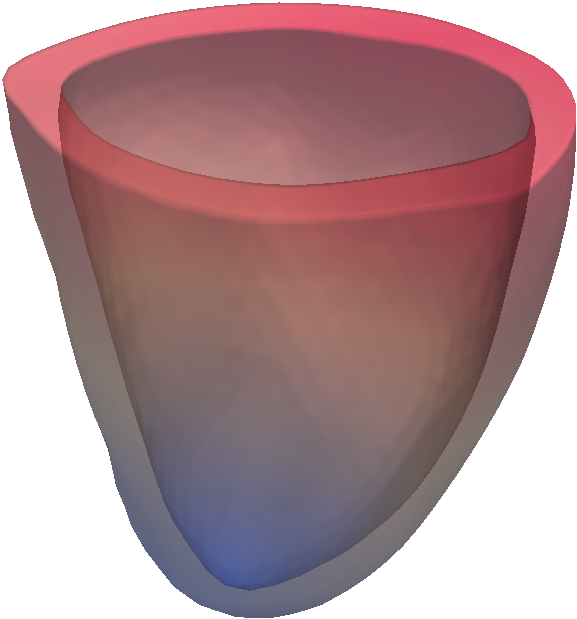}};

        \draw[arrow] (omega.east) -- ++(0.8,0) |- (alya_box.west);
        \draw[arrow] (omega.east) -- ++(0.8,0) |- (rom_box.west);
        \draw[arrow] (alya_box.east) node[above, right=-0.05cm, yshift=0.5cm]{\includegraphics[width=1cm]{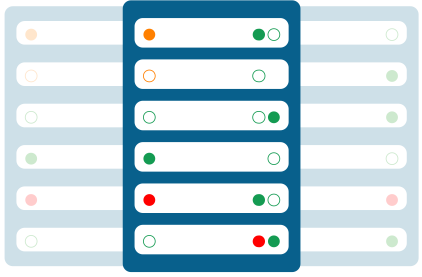}} -| ([xshift=-0.8cm] output.west) node[midway, rotate=-90, above, font=\footnotesize\bfseries, xshift=1.1cm] {Slow response} -- (output.west);
        \draw[arrow] (rom_box.east) node[below, right=-0.05cm, yshift=-0.5cm]{\Huge\faLaptop} -| ([xshift=-0.8cm] output.west) node[midway, rotate=90, above, font=\footnotesize\bfseries, xshift=1.05cm, yshift=-0.5cm] {Fast response} -- (output.west);
        \begin{scope}[on background layer]
            \draw[arrow2, draw=pinkELEM] (ssm_out.north) -- (alya_box.south);
            \draw[arrow2, draw=pinkELEM] ([yshift=-0.2cm] alya_box.east) -- ++(0.3, 0) |- ([xshift=3.8cm]$(alya_box.south)!0.5!(train_box.north)$) -| (snaps.north);       
            \draw[arrow2, draw=blueELEM] (ssm) -- (approx);
            \draw[arrow2, draw=blueELEM] (train.south) |- node[right=1pt, yshift=4pt, inner sep=1pt, font=\scriptsize] {$t$} (ml.north |- {$(train_box.south)!0.5!(rom_box.north)$})   -- (ml.north);
        \end{scope}

    \end{tikzpicture}
\caption{Overview of the methodology used to build the \surrogate. The central element of the workflow is the training phase, where a population of LV shapes is assembled and used to train an SSM. The SSM generates a cohort of synthetic shapes that serves as inputs for the 3D--0D EM simulations performed with the Alya-Alamak finite element solver. These EM simulations produce hemodynamic outputs, myocardial displacement, and local activation time snapshots, which are then used to train the surrogate. Once trained, it provides rapid predictions of all EM quantities of interest, offering a fast response alternative to the full EM solver.}
\label{fig:graphical_abstract}
\end{figure}

The objective of this study is to develop a computationally efficient \surrogate{} for predicting EM and hemodynamics outputs from LV geometry alone and to study the effect of ventricular morphology on cardiac function. Since all physical parameters of the EM model are kept fixed, the anatomy is the only source of variability across simulations. To capture this variability, we incorporate an SSM, which generates a large dataset of realistic LV geometries. As illustrated in Figure \ref{fig:graphical_abstract}, the methodology is structured into three distinct phases:
\begin{enumerate*}[label=(\roman*)] 
    \item generation of an SSM-derived cohort of anatomically plausible LV geometries (steps 1--4 of the training pipeline, dark block), followed by high-fidelity 3D--0D EM simulations to produce spatially and temporally resolved cardiac dynamics (red block); 
    \item extraction of the variables of interest, namely hemodynamic outputs $\emo$, myocardial displacement fields $\displ$, and the local activation time fields $\tact$ (step 5); 
    \item training of surrogate models for the rapid prediction of these quantities from LV anatomy (step 6 and blue block). 
\end{enumerate*}
These surrogate models are based on an LSTM network for hemodynamic predictions, and on data-driven ROMs for displacement and local activation time fields.

Once the surrogate is trained, a new LV mesh in point-to-point correspondence with the SSM template is projected onto the SSM to obtain the shape parameters $\widetilde{\param}$ (shape projector in Figure~\ref{fig:graphical_abstract}), such that $\Omega_h(\widetilde{\param}) \approx \Omega_h$. The anatomy therefore enters the surrogate only through $\widetilde{\param}$, complemented by time for the time-dependent outputs. The surrogate models provide a real-time alternative to traditional high-fidelity solvers while maintaining a high level of accuracy. We assess this accuracy at two levels: 
\begin{itemize}
    \item on a set of SSM-generated geometries never used for training, hereafter \emph{synthetic test set}. Since these shapes lie exactly in the SSM space, this set isolates the error of the surrogate models;
    \item on two patient-specific LV geometries that were excluded from the construction of the SSM, hereafter \emph{held-out test set}. This set allows us to distinguish between the errors introduced by the SSM approximation and those arising from the surrogate predictions.
\end{itemize}
Section \ref{sec:res-ssm} presents the LV anatomies used to construct the SSM that generates the synthetic dataset of LV shapes. Section \ref{sec:res-alya} describes the high-fidelity simulations carried out on these geometries, whose outputs are used to train the surrogate models evaluated in Section \ref{sec:res-surrogate-synthetic}. The results on the held-out test set are presented in Section \ref{sec:res-surrogate-heldout}, followed by the GSA in Section \ref{sec:res-gsa}. Finally, Section \ref{sec:res-computational-time} summarizes the computational cost of the proposed framework.

\subsection{Statistical shape modeling of ventricular morphology}\label{sec:res-ssm}

The original shape dataset used in this study comprises 35 real LV geometries spanning male and female sexes. Although these geometries capture genuine anatomical variability, the dataset is too limited to train a reliable surrogate model of cardiac EM. The first stage of our pipeline therefore addresses this limitation by building an SSM, which serves two purposes: generating a new set of anatomically plausible geometries and providing a compact representation in which healthy LV geometries can then be approximated. Throughout this work, LV shapes are characterized using four anatomical indices: myocardial volume, cavity volume, average wall thickness, and long-axis length (Section \ref{sec:met-lv-shapes}).

Of the 35 original LV geometries, 33 are used to construct the SSM, while the remaining two, one from a male and one from a female subject (hereafter $\testM$ and $\testF$), are kept as the held-out test set for the complete pipeline. Both are selected as typical examples of the cohort, being neither close to the mean shape nor outliers. The training geometries, represented in point-to-point correspondence, are first aligned using Procrustes analysis including scaling and subsequently decomposed using principal component analysis (PCA). The first 25 modes explain 99\% of the total shape variance and are retained for the rest of the study. Together with a scaling factor that restores the size removed by the Procrustes alignment, they define a parameter space of dimension $\nf=26$.

\begin{figure}[h!]
    \captionsetup[subfloat]{justification=centering}
    \centering
    \subfloat[Mean]{\label{fig:ssm_mean}\includegraphics[width=0.15\linewidth]{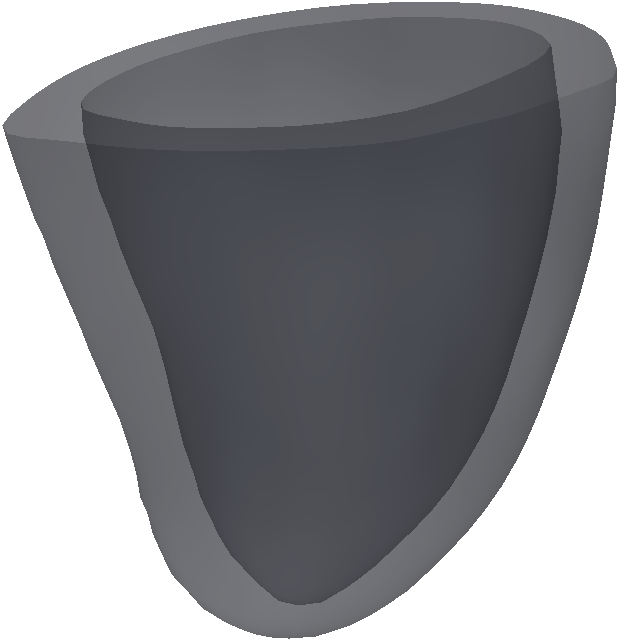}}\hfill
    \subfloat[Mode 1]{\label{fig:ssm_mode1}\includegraphics[width=0.16\linewidth]{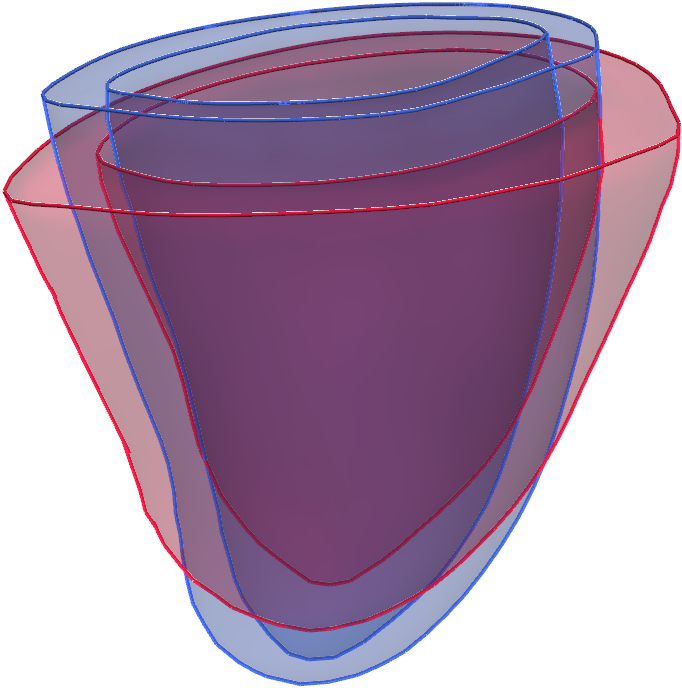}}\hfill
    \subfloat[Mode 2]{\label{fig:ssm_mode2}\includegraphics[width=0.15\linewidth]{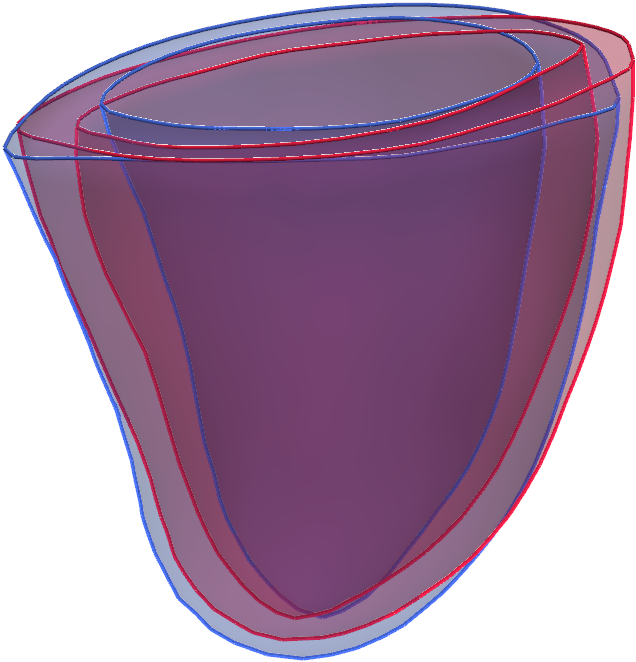}}\hfill
    \subfloat[Mode 3]{\label{fig:ssm_mode3}\includegraphics[width=0.16\linewidth]{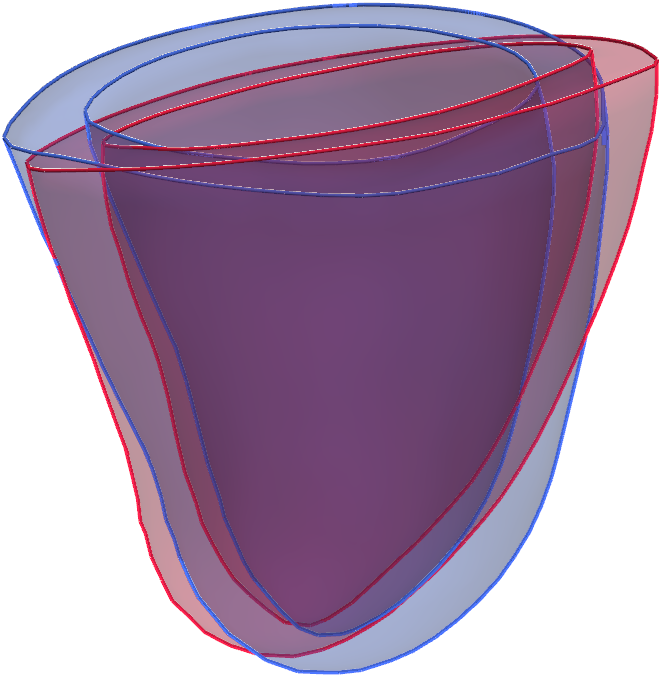}}\hfill
    \subfloat[Mode 4]{\label{fig:ssm_mode4}\includegraphics[width=0.15\linewidth]{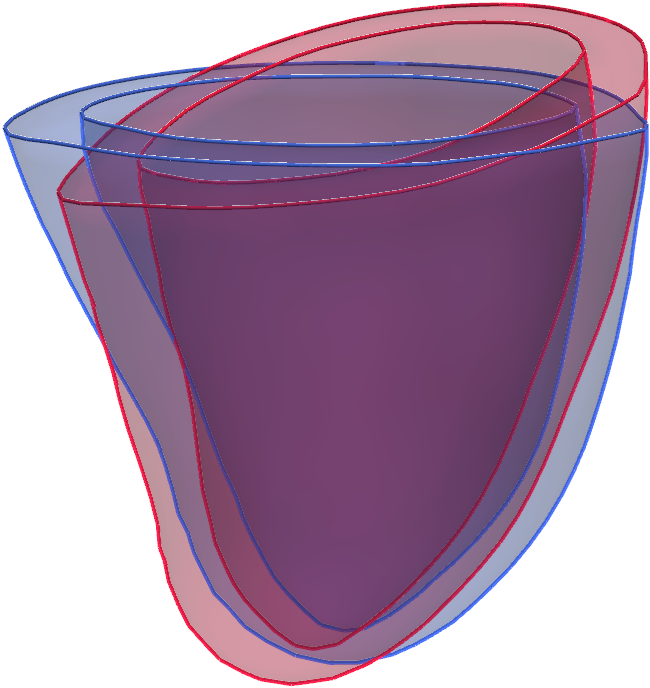}}\hfill
    \subfloat[Mode 5]{\label{fig:ssm_mode5}\includegraphics[width=0.15\linewidth]{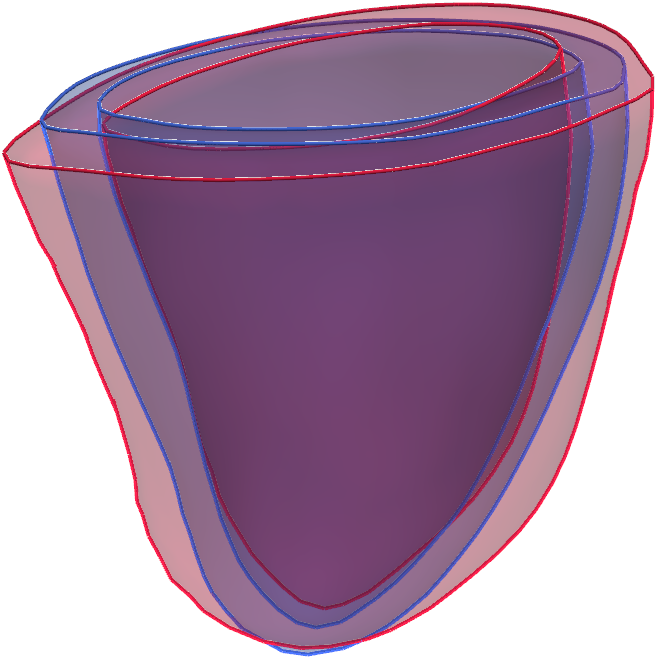}}
    \caption{Statistical shape model of the LV. (a) Mean shape $\overline{\boldsymbol{\omega}}$. (b)--(f) First five principal modes, shown as $\overline{\boldsymbol{\omega}}+3\sigma_i\boldsymbol{\psi}_i$ (red) and $\overline{\boldsymbol{\omega}}-3\sigma_i\boldsymbol{\psi}_i$ (blue).}
    \label{fig:pca_res}
\end{figure}

Let $\bar{\bm\omega}$, $\bm\psi_i$ and $\sigma_i$ denote the mean shape, the $i$-th principal mode, and the standard deviation (std) along that mode, respectively. Figure \ref{fig:pca_res} illustrates the mean shape and the first five principal modes, visualized as $\overline{\boldsymbol{\omega}}\pm3\sigma_i\boldsymbol{\psi}_i$ and rescaled to the average size of the dataset. The corresponding LV anatomical indices are reported in Table \ref{tab:ssm_modes}. The first mode, which explains 27\% of the total variance, primarily captures LV elongation, with taller ventricles exhibiting thinner walls. The second and fifth modes (16\% and 7\%, respectively) reflect a trade-off between wall thickness and cavity volume, whereas the third and fourth modes (13\% and 11\%, respectively) mainly capture changes in the orientation of the basal plane relative to the long axis. Together, these five modes explain 74\% of the total shape variance.

\begin{table}[h!]
    \centering
    \setlength{\tabcolsep}{4pt}
    \begin{NiceTabular}{lrrrrrrrrrrr}[cell-space-limits=1pt]
        \CodeBefore
          \columncolor{tabshade}{2,5-6,9-10}
        \Body
        \toprule
        \Block{2-1}{\textbf{LV index}} & \Block{2-1}{\textbf{Mean}} & \Block{1-2}{\textbf{Mode 1}} & & \Block{1-2}{\textbf{Mode 2}} & & \Block{1-2}{\textbf{Mode 3}} & & \Block{1-2}{\textbf{Mode 4}} & & \Block{1-2}{\textbf{Mode 5}} & \\
        && $\boldsymbol{-3\sigma_1}$ & $\boldsymbol{+3\sigma_1}$ & $\boldsymbol{-3\sigma_2}$ & $\boldsymbol{+3\sigma_2}$ & $\boldsymbol{-3\sigma_3}$ & $\boldsymbol{+3\sigma_3}$ & $\boldsymbol{-3\sigma_4}$ & $\boldsymbol{+3\sigma_4}$ & $\boldsymbol{-3\sigma_5}$ & $\boldsymbol{+3\sigma_5}$ \\
        \midrule
        \makecell[l]{Myocardial\\volume [mL]} & 73.63 & 58.03 & 86.46 & 97.19 & 51.35 & 83.70 & 64.09 & 73.44 & 75.70 & 56.63 & 91.72 \\\faintline
        \makecell[l]{Cavity\\volume [mL]} & 109.23 & 113.72 & 103.26 & 95.11 & 125.15 & 103.36 & 114.47 & 111.35 & 106.59 & 117.84 & 101.27 \\\faintline
        \makecell[l]{Wall\\thickness [mm]} & 6.8 & 5.3 & 8.4 & 9.2 & 4.6 & 7.6 & 6.0 & 6.8 & 6.9 & 5.3 & 8.4 \\\faintline
        \makecell[l]{Long-axis\\length [mm]} & 72.2 & 81.1 & 64.0 & 76.0 & 69.3 & 70.4 & 72.7 & 73.0 & 70.1 & 73.7 & 71.2 \\\faintline
        \makecell[l]{Variance\\explained [\%]} & & \Block{1-2}{27} && \Block{1-2}{16} && \Block{1-2}{13} && \Block{1-2}{11} && \Block{1-2}{7} & \\
        \bottomrule
    \end{NiceTabular}
    \caption{LV anatomical indices of the mean shape and of the shapes obtained along the first five modes.}
    \label{tab:ssm_modes}
\end{table}

\begin{figure}[h!]
    \centering
    \includegraphics{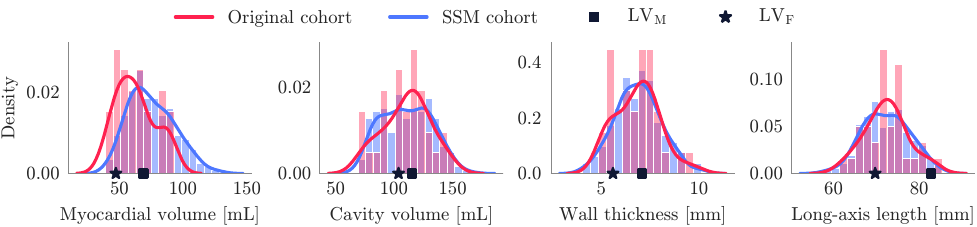}
    \caption{Distribution of the four main LV anatomical indices for the original cohort (33 geometries) and the SSM-generated cohort (200 geometries), shown as normalized histograms with kernel density estimates. The markers on the horizontal axes indicate the values of the two test geometries, $\testM$ and $\testF$.}
    \label{fig:ssm_hist}
\end{figure}

The trained SSM is used to generate new LV geometries. Specifically, we synthesize a dataset of parameter-dependent meshes, $\mathcal{D}_{\Omega}=\{\Omega_h(\param_i)\}_{i=1}^{\np}$, $\np=200$, where the parameter vectors $\param_i$, corresponding to the PCA shape coefficients plus the scaling factor, are sampled using Sobol sequences. Figure \ref{fig:ssm_hist} compares the distributions of the four LV anatomical indices for the 33 geometries used to construct the SSM and the 200 geometries generated from it, and marks the values of $\testM$ and $\testF$. Since the two cohorts differ in size, histograms and density estimates are normalized to unit area, so that the figure compares the shapes of the distributions rather than the number of samples. Overall, the synthetic distributions reproduce the main characteristics of the original cohort and cover approximately the same range of values, while providing denser and more uniform sampling. The agreement is particularly evident for wall thickness and long-axis length, whose distributions show similar central values and overall shapes in the two cohorts. Myocardial volume is right-skewed in both cohorts, although the synthetic distribution is shifted toward slightly larger values. The synthetic cavity volume distribution is flatter than the original one, with volume ranges that were sparsely populated in the original cohort being more densely sampled. 
The test geometry $\testM$ lies close to the center of the cohort distribution for all indices except long-axis length, for which it falls in the upper part of the distribution, whereas $\testF$ has a small wall thickness and, correspondingly, a small myocardial volume, while its cavity volume and long-axis length are close to the cohort average.

\begin{figure}[h!]
    \centering
    \includegraphics{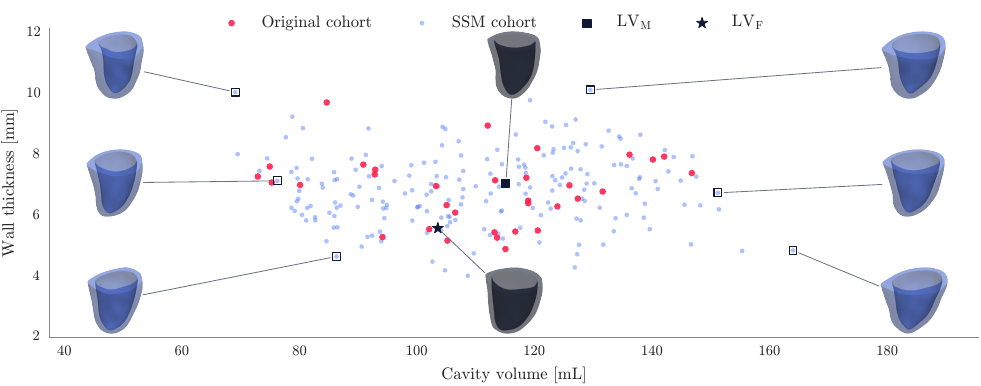}
    \caption{Cavity volume versus wall thickness for the original cohort, the SSM-generated cohort and the two held-out test geometries $\testM$ and $\testF$. }
    \label{fig:selected_shapes}
\end{figure}

Figure \ref{fig:selected_shapes} shows the original and SSM-generated cohorts, together with the two test geometries, in the plane defined by cavity volume and wall thickness. The SSM-generated geometries cover the region occupied by the original cohort more uniformly, filling sparsely populated areas without extending substantially beyond it. To illustrate the anatomical variability across this plane, the figure also shows the SSM geometries closest to the corners and to the left and right midpoints of the generated cloud, i.e.\ combinations of small or large cavities with thin or thick walls, as well as $\testM$ and $\testF$. Since these shapes are selected systematically rather than at random, they provide a representative view of the extremes of the generated cohort.

\subsection{High-fidelity solutions}\label{sec:res-alya}
We use the LV shape database $\mathcal{D}_\Omega$ as input for high-fidelity, or full order model (FOM), EM simulations performed with the finite element solver Alya-Alamak \cite{Casoni2015, Vazquez2016, santiago2018}, in which a 3D EM model of the LV is coupled to a 0D closed-loop circulation model describing the remaining cardiac chambers, namely the right ventricle (RV) and the left and right atria (LA, RA), as well as the systemic and pulmonary circulations. All simulations share the same EM and circulatory system parameters, with fibers generated on each mesh by the same rule-based procedure \cite{doste2019}, and electrical activation initiated at the same apical node. Since all meshes are in point correspondence, this node corresponds to the same anatomical location in every geometry, so that the differences between simulations arise solely from the geometry. For comparison purposes, the same simulations are also performed on the original cohort of 33 LV geometries and on the two held-out test cases. This allows us to verify that the EM outputs generated from the synthetic anatomies are consistent with those obtained from real anatomies.

From the last beat of each simulation, we extract the displacement field $\displ(\bm x, t)$ and local activation time field $\tact(\bm x)$, together with 20 hemodynamic transients collected in the vector $\emo(t)$ containing: the volumes and pressures of the four cardiac chambers, $V_\mathrm{LV}$, $V_\mathrm{RV}$, $V_\mathrm{LA}$, $V_\mathrm{RA}$, $p_\mathrm{LV}$, $p_\mathrm{RV}$, $p_\mathrm{LA}$, and $p_\mathrm{RA}$; the pressures and flow rates in the systemic and pulmonary arterial and venous compartments, $p_\mathrm{AR}^\mathrm{SYS}$, $p_\mathrm{VEN}^\mathrm{SYS}$, $p_\mathrm{AR}^\mathrm{PUL}$, $p_\mathrm{VEN}^\mathrm{PUL}$, $Q_\mathrm{AR}^\mathrm{SYS}$, $Q_\mathrm{VEN}^\mathrm{SYS}$, $Q_\mathrm{AR}^\mathrm{PUL}$, and $Q_\mathrm{VEN}^\mathrm{PUL}$; and the flow rates through the mitral, aortic, tricuspid, and pulmonary valves, $Q_\mathrm{MV}$, $Q_\mathrm{AV}$, $Q_\mathrm{TV}$, and $Q_\mathrm{PV}$.

\begin{figure}[h!]
    \centering
    \includegraphics{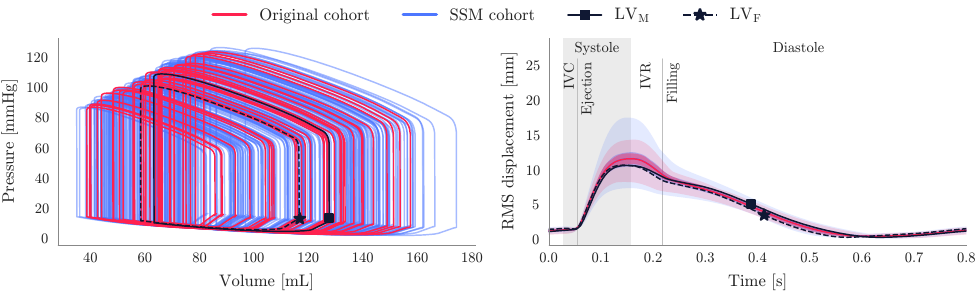}
    \caption{Last-heartbeat EM simulation results for the original and SSM-generated cohorts and held-out test geometries $\testM$ and $\testF$. Left: LV PV loops. Right: volume-weighted RMS displacement, with cohort means (solid lines), min–max ranges (light bands), and interquartile ranges (dark bands). Gray shading marks systole; thin lines separate IVC from ejection and IVR from filling, with phase limits averaged over the SSM cohort.}
    \label{fig:all_pv-loops}
\end{figure}

Figure \ref{fig:all_pv-loops} summarizes the response of the original cohort, the SSM-generated anatomies, and the two held-out test geometries $\testM$ and $\testF$. 
The left panel shows the LV pressure-volume (PV) loops obtained from the last heartbeat of each simulation. The anatomical variability introduced by the SSM is reflected in the cardiac function metrics. The loops generated from the SSM cohort fill the gaps between those of the original cohort and extend the explored range of ventricular volumes, particularly toward larger end-diastolic values. At the same time, they preserve the characteristic morphology of the PV loops observed in the real anatomies, including the isovolumetric phases, systolic pressure levels and diastolic filling behavior. These results indicate that the SSM enriches the space of functional responses without generating unrealistic pressure-volume cardiac dynamics. The two held-out test geometries lie near the center of the distribution of PV loops, consistently with their selection as typical cases of the original cohort. This suggests that, also in terms of cardiac function response, they provide suitable benchmarks for assessing the predictive capability of the surrogate models developed in the following sections.
The right panel of the figure reports the volume-weighted root mean squared (RMS) nodal displacement with respect to the reference configuration of each mesh, providing a compact measure of the global mechanical deformation of the LV. The cardiac phases are marked in the figure: the displacement remains small at the end of diastole and during isovolumetric contraction (IVC), increases rapidly during ejection, peaks near the end of ejection, and then decreases during isovolumetric relaxation (IVR) and ventricular filling. As observed for the PV loops, the SSM cohort spans a wider range of responses than the original cohort, particularly near the systolic peak, while maintaining the same overall temporal behavior. Both held-out test geometries remain within the central portion of the distribution throughout the cardiac cycle.

\begin{figure}[h!]
    \centering
    \includegraphics[width=\linewidth]{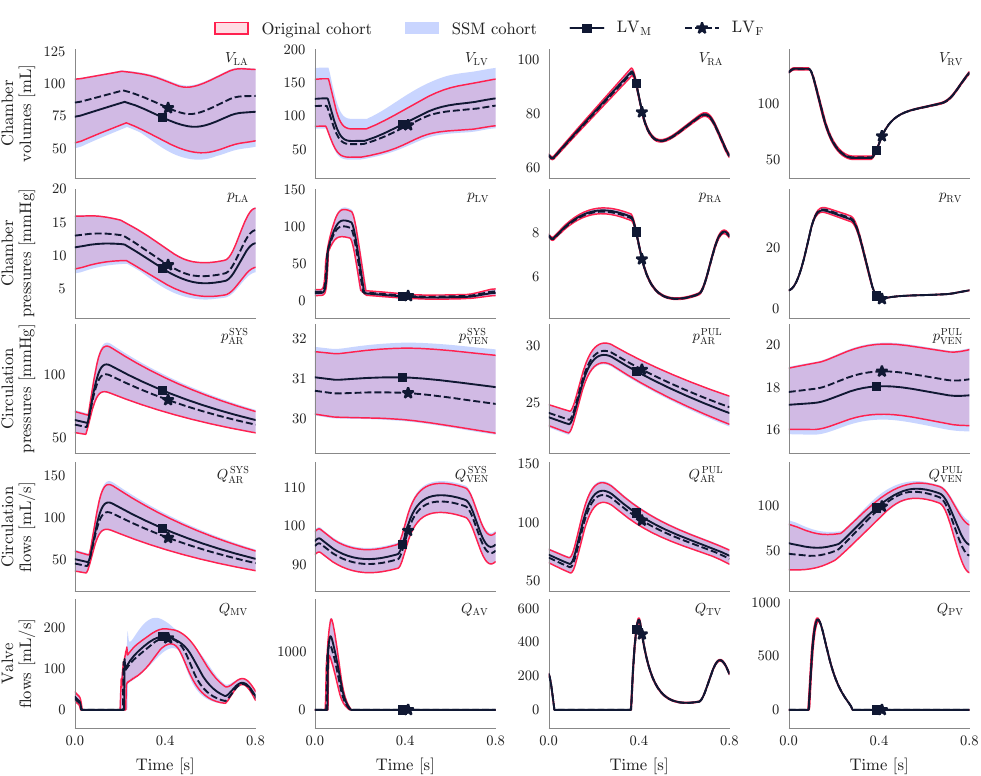}
    \caption{Hemodynamic outputs of the FOM solutions, extracted from the last heartbeat, for the original cohort (red band), the SSM-generated cohort (blue band) and the two held-out test geometries $\testM$ and $\testF$ (solid and dashed line, respectively).}
    \label{fig:hemos_stats}
\end{figure}

Figure \ref{fig:hemos_stats} shows the 20 hemodynamic outputs extracted from the final heartbeat. The SSM-generated cohort covers or slightly enlarges the range of the original one for all outputs. For most variables, the two ranges are nearly coincident, consistent with the similar distributions of the geometric indices (Figure \ref{fig:ssm_hist}). A clear extension is observed only for the outputs most directly related to LV size and filling, namely $V_{\mathrm{LV}}$ and $Q_{\mathrm{MV}}$. Systemic arterial pressures and flows are only marginally extended, while the ranges associated with the right heart and pulmonary circulation remain narrow in both cohorts. This behavior is expected, since the LV is the only chamber modeled in 3D and the remaining compartments are influenced by geometry only indirectly, through their bidirectional coupling with the LV dynamics. Both held-out test geometries fall within the ranges of both cohorts.

\begin{figure}[h!]
    \centering
    \includegraphics[width=\linewidth]{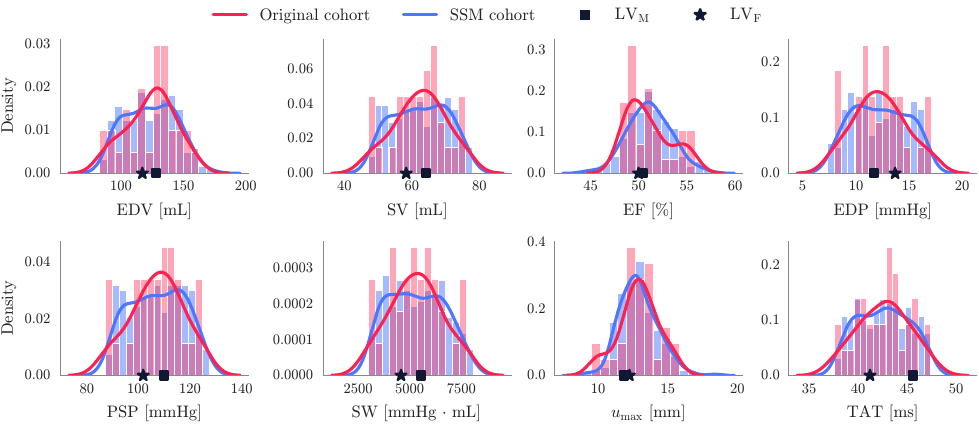}
    \caption{Distributions of the eight QoIs obtained from the last heartbeat of the high-fidelity EM simulations for the original cohort and the SSM-generated cohort: EDV, SV, EF, EDP, PSP, SW, $\umax$, and $\tat$. Histograms are normalized to unit area as probability densities, and solid lines show kernel density estimates. Markers on the horizontal axes indicate the values of the two held-out test geometries, $\testM$ and $\testF$.}
    \label{fig:alya-histograms}
\end{figure}

We define six LV biomarkers derived from the LV PV loops that will be used throughout the rest of this work: end-diastolic volume (EDV), stroke volume (SV), ejection fraction (EF), end-diastolic pressure (EDP), peak systolic pressure (PSP), and stroke work (SW). Furthermore, to characterize the electrical and mechanical response of the LV, we additionally consider the maximum displacement magnitude over space and time, $\umax=\textstyle\max_{\bm x, t}|\displ(\bm x,t)|$, and the total activation time, $\tat=\textstyle\max_{\bm x} \tact(\bm x)$.
The distributions of these quantities of interest (QoIs) are shown as unit-area normalized histograms in Figure \ref{fig:alya-histograms}. For all quantities, the distributions obtained from the SSM-generated anatomies closely match those of the original cohort while covering a slightly broader range of values. Consistent with the observations from the PV loops, the SSM enriches the variability of the dataset without creating a separate hemodynamic population. Instead, it provides a denser sampling of the physiological response space represented by the original cohort. The two held-out test geometries lie within the central region of the distributions for most QoIs. While $\umax$ is slightly below the center of the distribution for both cases and $\tat$ for $\testM$ lies toward the upper end of the distribution, all values remain well within the variability spanned by the simulated cohorts.

Overall, these results indicate that the SSM-generated geometries substantially enrich the anatomical and functional variability of the dataset while remaining consistent with the physiological behaviors observed in the original cohort, thereby providing a suitable basis for the training of cardiac EM surrogate models.

\subsection{Accuracy of the \surrogate}\label{sec:res-surrogate-synthetic}
The high-fidelity dataset comprises $\np=200$ EM simulations, from which we extract the hemodynamic outputs $\emo(t^n;\param_i)\in\mathbb{R}^{20}$, the local activation time field $\tact(\bm x_j;\param_i)$, and the displacement field $\displ(\bm x_j,t^n;\param_i)$, for $i=1,\dots,\np$, $j=1,\dots,\nh$, and $n=1,\dots,\nt$. Each parameter vector $\param_i\in\R^{\nf}$, with $\nf=26$, encodes the geometry and thus defines the computational domain $\Omega(\param_i)$. The spatial discretization has $\nh=\num{130627}$ nodes, and the temporal discretization has $\nt = 321$ time instants, obtained by subsampling the FOM output over the last heartbeat (Section \ref{sec:met-surrogate}). 

We employ an LSTM network to approximate the hemodynamic outputs and data-driven ROMs for the displacement and local activation time fields. The ROMs combine POD, which reduces the dimension of each field, with residual fully connected (ResFC) networks that approximate the modal coefficients. The 200 geometries are split into a training set of 180 shapes and a synthetic test set of 20 randomly selected shapes, which is never used for training or hyperparameter tuning. The hyperparameters are tuned by cross-validation on the training set, after which the selected models are retrained on all 180 shapes with 10 different random seeds to assess the sensitivity to network initialization (see Section \ref{sec:tuning}).

In the rest of this section, we assess the accuracy of the surrogate models with metrics tailored to the three types of output. For the hemodynamic time series, we use the root mean squared error (RMSE) over the heartbeat, which measures the average deviation from the reference signal, and its normalized version (nRMSE), obtained by dividing the RMSE by the range of the reference signal, so that outputs with different units and magnitudes can be compared. For scalar quantities, namely the LV biomarkers extracted from the PV loops, we use the absolute error ($\eabs$), i.e., the absolute difference between the approximated and reference values, and the relative error ($\erel$), i.e., the absolute error normalized by the magnitude of the reference value. For the displacement and local activation time fields, we use the RMSE over the mesh nodes (and over time for the displacement); the relative $L_2$ error ($\lduerel$), which quantifies the overall discrepancy relative to the magnitude of the reference; and the $\linf$ error, which captures the maximum pointwise deviation. All normalized and relative errors are expressed in percent.

\paragraph{Predicting hemodynamic outputs}

We approximate the hemodynamic time series with an LSTM network that, processing the last heartbeat as a sequence, maps the geometric parameters $\param_i$ and the time $t^n$ to the 20-dimensional vector $\emo(t^n;\param_i)$ of hemodynamic outputs. 

\begin{figure}[h!]
    \centering
    \includegraphics[width=\linewidth]{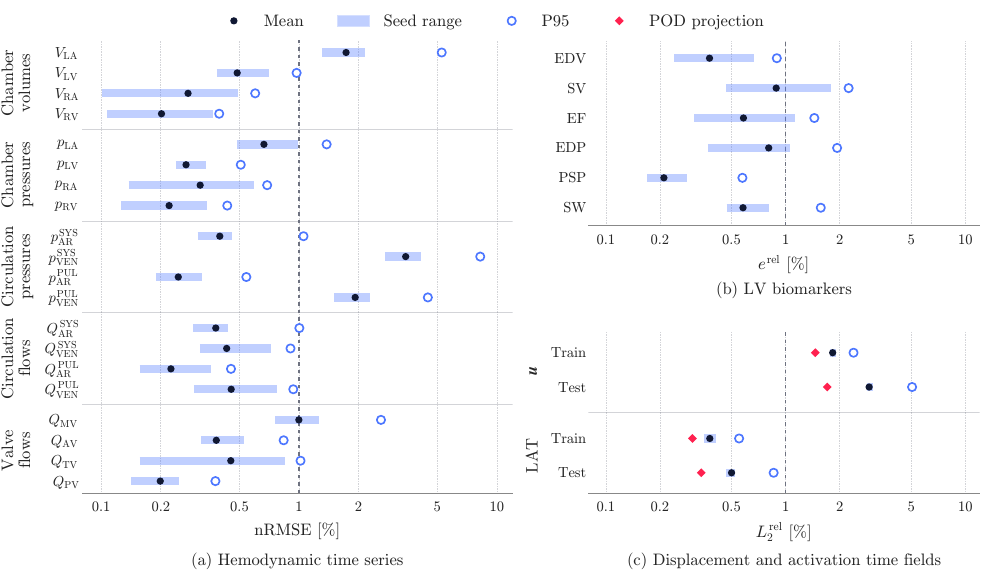}
    \caption{Accuracy of the surrogate models on the synthetic dataset, on a logarithmic scale. (a) nRMSE for hemodynamic time series and (b) $\erel$ for LV biomarkers on the synthetic test set; (c) $\lduerel$ for displacement and local activation time fields on the synthetic training and test sets. Black dots indicate mean errors, shaded bars the seed ranges, and blue circles the P95. Red diamonds in (c) indicate the POD projection error. The dashed line marks the 1\% level.}
    \label{fig:synthetic_errors}
\end{figure}

Panel (a) of Figure \ref{fig:synthetic_errors} shows, for each output, the mean and the 95th percentile (P95) of the nRMSE over all seed--geometry pairs, and the seed range, i.e., the minimum and maximum, over the 10 seeds, of the mean error across the synthetic test geometries. The mean nRMSE is below 1\% for 16 of the 20 outputs, while the P95 remains below 1.5\% for 16 outputs. The largest mean errors occur for the systemic and pulmonary venous pressures. However, their absolute RMSE remains below \SI{0.02}{\mmHg}, indicating that the larger nRMSE values arise primarily from the limited dynamic range of these signals. Among the remaining outputs, the LA volume and mitral valve flow exhibit the largest P95 values, suggesting that a small number of geometries are more difficult to predict accurately than the typical case. The seed ranges span less than one percentage point for all outputs except $p_\mathrm{VEN}^\mathrm{SYS}$, and the mean nRMSE of every seed remains below 1\% for all outputs except $V_\mathrm{LA}$, $Q_\mathrm{MV}$ and the two venous pressures. The choice of the seed therefore changes the accuracy only marginally, indicating that the predictive performance is largely insensitive to network initialization and other stochastic aspects of training.

Beyond the time series, we evaluate the accuracy of the LV biomarkers computed from the LV PV loops and introduced for the high-fidelity model in Section \ref{sec:res-alya}, namely EDV, SV, EF, EDP, PSP and SW. For each metric, panel (b) shows the mean, seed range, and P95 of the relative error $\erel$. The mean relative error is below 1\% and the P95 below 2.3\% for all six biomarkers. The high accuracy of the predicted waveforms translates directly into accurate estimates of the derived LV biomarkers. As for the time series, the seed ranges are narrow in absolute terms, and the mean error of every seed remains below 2\% for all biomarkers, showing that the accuracy of the LV biomarkers is robust across different training realizations. Overall, these results indicate that the LSTM surrogate accurately reproduces both the full hemodynamic waveforms and the clinically relevant biomarkers derived from them, with limited sensitivity to the stochastic aspects of training.

\paragraph{Predicting displacement and local activation time}
The surrogate models for displacement $\displ(\bm x, t; \param)$ and local activation time $\tact(\bm x; \param)$ are data-driven ROMs. The first step consists of assembling a snapshot matrix whose columns contain the corresponding high-fidelity solutions. To reduce the memory footprint of the snapshot matrix, both fields are restricted to the coarse mesh from which the fine simulation mesh is obtained by uniform refinement (see Section \ref{sec:met-em}), and all errors are computed on the coarse mesh nodes. 
Using the same synthetic training and test sets of the hemodynamic study, POD is applied to the training snapshots to extract a reduced basis for each field. For the displacement field, the first 50 modes are retained, capturing 99.98\% of the cumulative energy, whereas for the local activation time field, 15 modes are sufficient to capture more than 99.99\%. A ResFC network is then trained to map time and geometric parameters (geometric parameters only for the local activation time) to the corresponding POD coefficients. The hyperparameters are tuned independently for each field, and the training procedure is repeated with 10 different random seeds to assess robustness and variability.

Panel (c) of Figure \ref{fig:synthetic_errors} compares the $\lduerel$ of the POD projection with that of the complete ROM on the synthetic training and test sets. The projection error quantifies the loss due to truncating the reduced basis, whereas the prediction error also includes the contribution of the ResFC network that predicts the modal coefficients. On the training set, the prediction error is close to the projection error for both fields, indicating that the network accurately learns the mapping from the geometric parameters to the reduced coordinates. On the test set, the projection error increases only marginally, showing that the reduced basis also represents unseen geometries well, whereas the prediction error grows more, particularly for the displacement. The loss of accuracy on unseen geometries is therefore mainly due to the regression of the modal coefficients rather than to the reduced basis. Nevertheless, the mean test $\lduerel$ remains below 3\% for $\displ$ and below 0.6\% for $\tact$, confirming that the reconstructed fields closely match the high-fidelity solutions over the entire domain. The seed ranges, barely visible in panel (c), span less than 0.2 percentage points, indicating a stable training process. The P95 of the displacement error on the test set is about twice that on the training set, suggesting that a few geometries are more difficult to predict.

\begin{figure}[h!]
    \centering
    \includegraphics{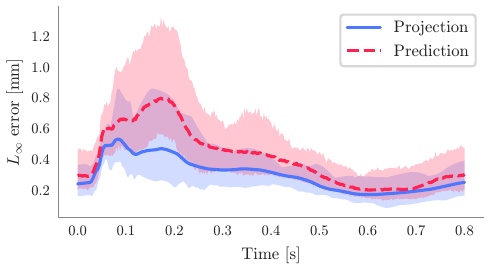}
    \caption{Time evolution of the projection and prediction $\linf$ error on the synthetic test set: lines show the mean over the test geometries and shaded areas the 5th--95th percentile range, after averaging over the 10 seeds.}
    \label{fig:u_trend_time}
\end{figure}

Finally, Figure \ref{fig:u_trend_time} shows the time evolution of the projection and prediction $\linf$ errors, computed over the mesh at each time step and summarized by the mean and the 5th–95th percentile range over the test geometries. Both remain small throughout the cardiac cycle, although a clear peak is observed during the early contraction phase, when the displacement field changes most rapidly. The prediction values are consistently higher and display a wider band, but follow the same temporal trend as the projection ones. During the relaxation and filling phases, both metrics gradually decrease and converge to similar levels. These results indicate that the ROM accurately reproduces the displacement dynamics over the entire heartbeat, with the largest discrepancies concentrated around the onset of contraction.

\subsection{Predicting EM outputs with the held-out test set}\label{sec:res-surrogate-heldout}
This section presents the output of the complete pipeline of the surrogate models developed in this work. The two anatomies of the original cohort excluded from the SSM construction, $\testM$ and $\testF$, are used here as the held-out test of the methodology. For displacement and local activation time fields, the pipeline also includes a final interpolation step that maps the solutions predicted on the coarse meshes onto the original fine ones. For this assessment, the surrogate models are retrained on all 200 synthetic geometries with the hyperparameters selected in Section \ref{sec:res-surrogate-synthetic}.

The first step consists of projecting the two reference meshes onto the SSM, yielding the geometric parameter vectors $\mutestM$ and $\mutestF$, which are used as inputs to the surrogate models. The resulting SSM meshes represent the closest approximation of the reference geometries within the SSM space. Table \ref{tab:ssm_vs_true} compares these SSM meshes with the original reference ones. Since the two geometries are in point-to-point correspondence, their difference is measured as the Euclidean distance between corresponding surface points, and both the mean distance and the P95 are reported. The mean distance is below \SI{1}{\mm} for both meshes, while the P95 is about twice the mean, indicating that the larger deviations are concentrated in a limited portion of the surface, mainly at the base and around the septum, where the geometry is less smooth. In contrast, the LV anatomical indices used to characterize the shapes are well preserved by the SSM, with relative differences of about 2\% or less. Moreover, the differences in myocardial volume, cavity volume and wall thickness have opposite signs for the two meshes, so the SSM shows no evidence of a systematic bias. 

\begin{table}[h!]
    \centering
        \begin{NiceTabular}{l
        S[table-format=+1.2,retain-explicit-plus] @{\ } c
        S[table-format=+1.2,retain-explicit-plus] @{\ } c}
        \CodeBefore
          \columncolor{tabshade}{2-3}
        \Body
        \toprule
        \bf Quantity & \multicolumn{2}{c}{$\boldsymbol\testM$} & \multicolumn{2}{c}{$\boldsymbol\testF$} \\
        \midrule
        Mean surface distance [mm]       & \multicolumn{2}{c}{0.71} & \multicolumn{2}{c}{0.75} \\\faintline
        P95 surface distance [mm] & \multicolumn{2}{c}{1.42} & \multicolumn{2}{c}{1.66} \\
        \hline
        Myocardial volume difference [mL] & +1.46 & ($+$2.12\%) & -0.62 & ($-$1.31\%) \\\faintline
        Cavity volume difference [mL]     & -1.42 & ($-$1.24\%) & +0.25 & ($+$0.24\%) \\\faintline
        Wall thickness difference [mm]    & +0.11 & ($+$1.52\%) & -0.11 & ($-$2.01\%) \\\faintline
        Long-axis length difference [mm]            & +1.04 & ($+$1.26\%) & +0.42 & ($+$0.61\%) \\
        \bottomrule
    \end{NiceTabular}
    \caption{Comparison between the true test meshes and their SSM reconstructions through the distance between the two surfaces and the LV anatomical indices.}
    \label{tab:ssm_vs_true}
\end{table}

In the following analysis, we compare 
\begin{enumerate*}[label=(\roman*)]
    \item the reference solution, obtained from the FOM simulation on the original held-out test meshes $\testM$ and $\testF$;
    \item the SSM solution, obtained from the FOM simulation on the corresponding SSM meshes $\Omega_h(\mutestM)$ and $\Omega_h(\mutestF)$;
    \item the surrogate solution, predicted by the trained surrogate models.
\end{enumerate*}
Since all meshes share the same coarse topology and are refined in the same way, the three solutions are compared node by node on the fine mesh. The surrogate predictions, computed on the coarse mesh, are transferred to the fine mesh by linear interpolation within the coarse elements.
The purpose of this analysis is to quantify the discrepancy between the surrogate predictions and the reference solutions. This discrepancy originates from two distinct sources: the geometric approximation introduced by projecting the reference meshes onto the SSM and the approximation error of the surrogate itself. Accordingly, we report the geometric error (SSM vs.\ reference solution), the surrogate error (surrogate vs.\ SSM solution), and the total error (surrogate vs.\ reference solution). Considering all three solutions simultaneously makes it possible to identify and quantify the contribution of each source of error separately.

\begin{figure}[h!]
    \centering
    \subfloat[PV loops]{\includegraphics{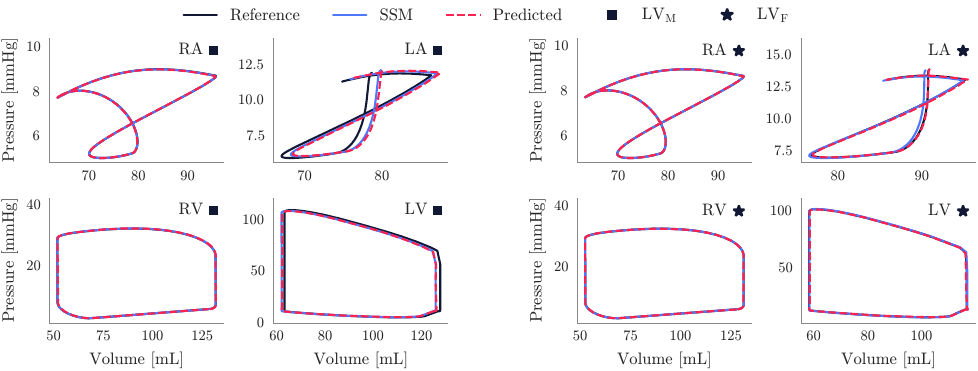}}\\
    \subfloat[Remaining hemodynamic outputs]{\includegraphics{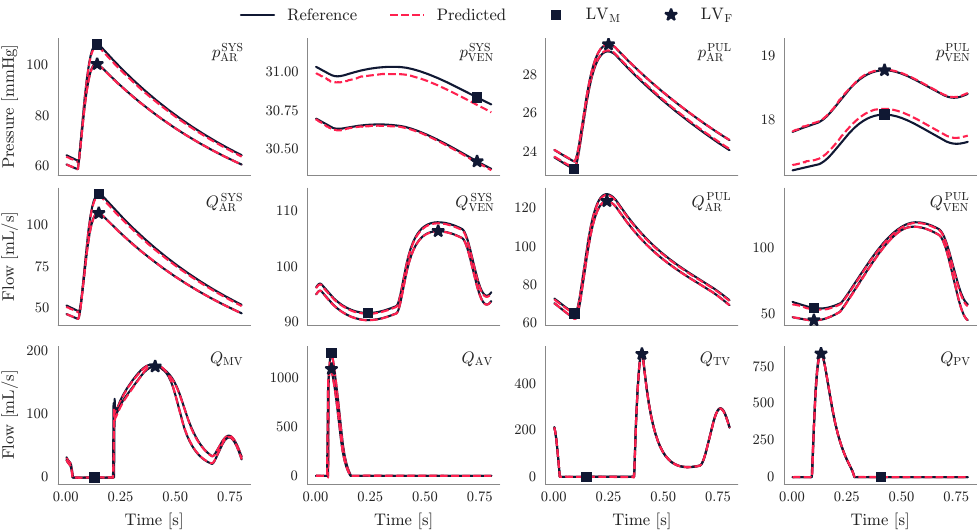}}
    \caption{Hemodynamic predictions for the two held-out LV geometries. (a) PV loops in the four cardiac chambers for $\testM$ (first two columns) and $\testF$ (last two columns). (b) Time evolution of the 12 remaining hemodynamic outputs over the last heartbeat. Reference solutions (black), SSM solutions (blue, panel (a) only) and surrogate predictions (red dashed) are compared.}
    \label{fig:test_pv_loops}
\end{figure}

\paragraph{Hemodynamic outputs}
Panel (a) of Figure \ref{fig:test_pv_loops} shows the PV loops of the four cardiac chambers for the two test geometries. For both meshes, the predicted loops are nearly indistinguishable from the SSM ones, showing that the LSTM accurately reproduces the pressure and volume dynamics in all four chambers. The right-heart loops also closely match the reference solution. The largest deviations from the reference appear in the LA and LV of $\testM$, where the loops are slightly shifted in volume. Since the SSM solution shows the same shift, this mismatch is mainly due to the SSM approximation of the geometry rather than to the surrogate model. For $\testF$, only minor differences are visible.
Panel (b) shows the time evolution of the remaining 12 hemodynamic outputs of the 20 considered, over the last heartbeat for the reference and surrogate solutions. The SSM solution is omitted here, as it closely matches the LSTM prediction and our focus is therefore on the total error with respect to the reference. For both geometries, the flows and the right-heart quantities are nearly indistinguishable from the reference ones. The largest discrepancies occur in the pulmonary and systemic venous pressures, mainly for $\testM$. The pulmonary venous pressure, being directly upstream of the LA, shows an offset similar to that observed in panel (a). Venous pressures vary only slightly during the heartbeat, making small deviations appear more pronounced. Overall, the predicted waveforms closely follow the reference solutions throughout the cardiac cycle, preserving both peak amplitudes and the timing of the main hemodynamic events.

\begin{figure}[h!]
    \centering
    \includegraphics[width=\linewidth]{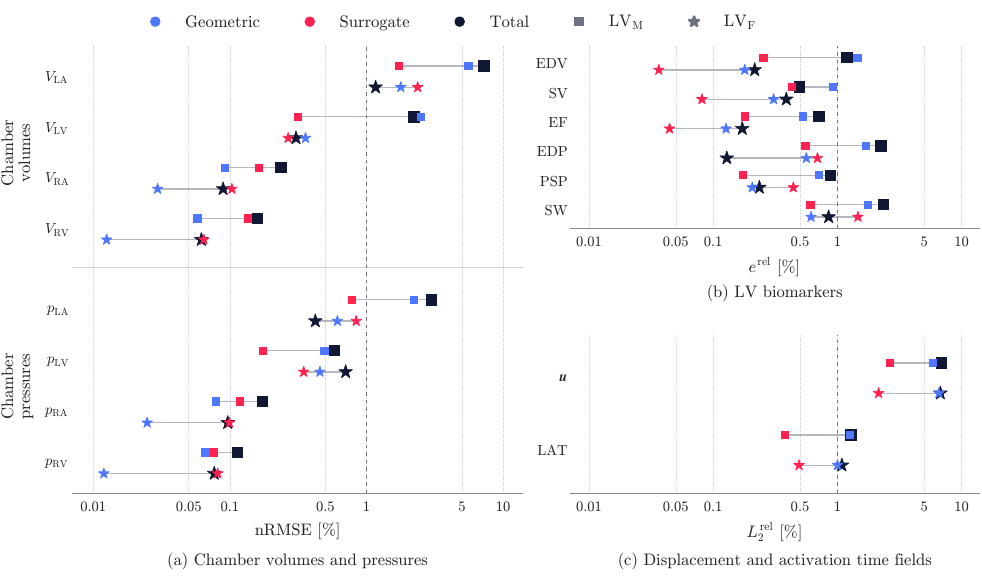}
    \caption{Error decomposition for the two held-out LV geometries, $\testM$ (squares) and $\testF$ (stars), on a logarithmic scale. (a) nRMSE for chamber volumes and pressures, (b) $\erel$ for LV biomarkers, and (c) $\lduerel$ for displacement and local activation time fields. Geometric (blue), surrogate (red) and total (black) errors are reported separately. The dashed line marks the 1\% level.}
    \label{fig:final_test_errors}
\end{figure}

Panels (a) and (b) of Figure \ref{fig:final_test_errors} complement Figure \ref{fig:test_pv_loops} with a quantitative assessment of the geometric, surrogate and total errors. For the time-dependent quantities (pressures and volumes in the four chambers) we use the nRMSE, whereas for the scalar biomarkers we use the relative error $\erel$.
The results confirm the trends observed in Figure \ref{fig:test_pv_loops}. The right heart is reproduced very accurately, with all errors below 0.25\% for both geometries. The largest errors occur in the LA of $\testM$, with a total nRMSE of about 7\% for the volume and 3\% for the pressure, and are dominated by the geometric contribution; the same holds for the LV volume. For $\testF$, the geometric error is much smaller, and the surrogate becomes the main source of error in the LA. Here the total error is even lower than either contribution, meaning that the two errors partially compensate. Despite the larger discrepancies in the LA time series, the LV biomarkers in panel (b) are accurately predicted for both geometries, with all total relative errors below 2.4\%. Consistently with the time series, the geometric contribution dominates for $\testM$, whereas for $\testF$ the two contributions are comparable and all total errors remain below 1\%.

\begin{figure}[h!]
    \centering
    \subfloat[$\displ$ for $\testM$ at time $t=$\SI{0.142}{\second}]{\includegraphics{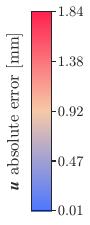}\qquad
                        \includegraphics[width=0.2\linewidth]{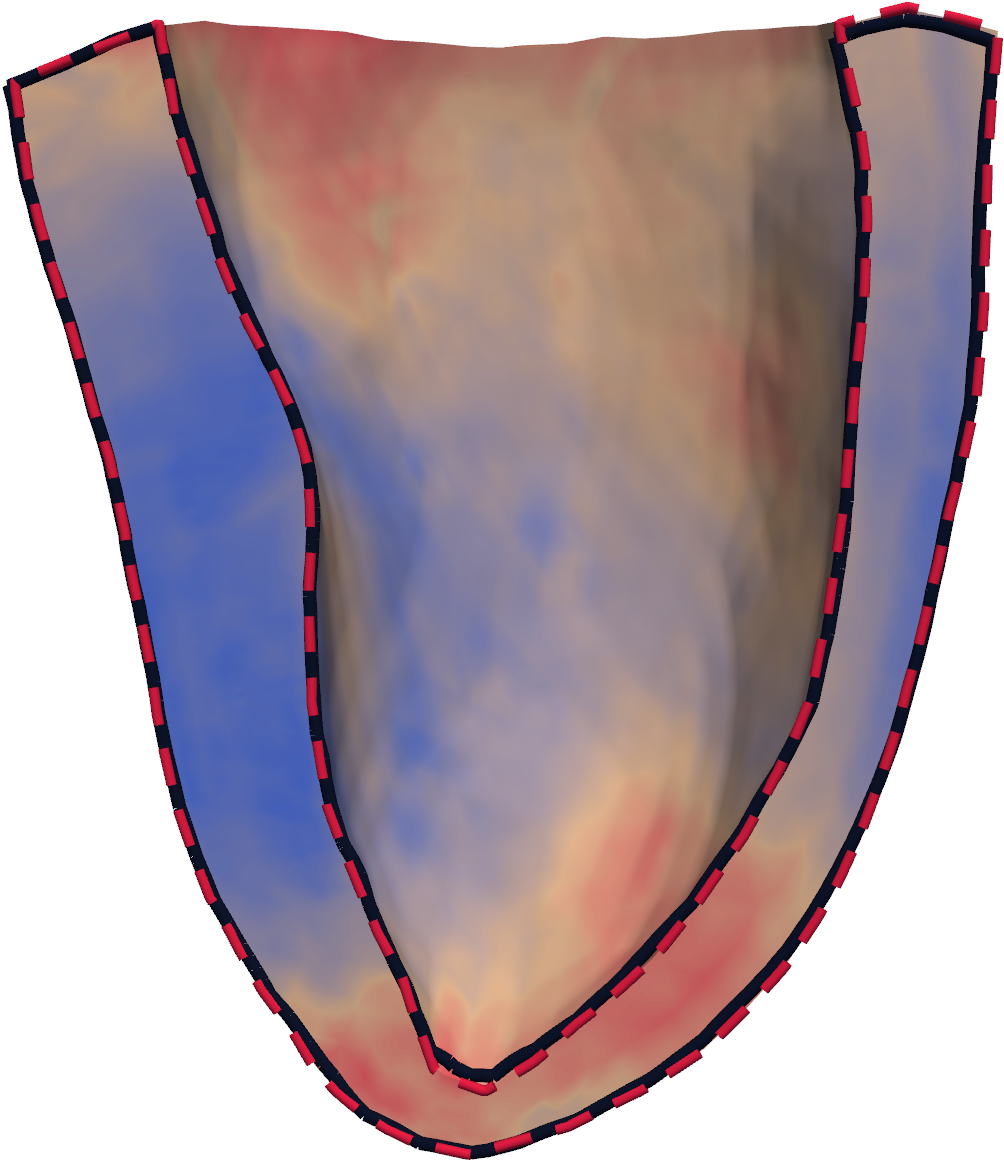}\qquad
                        \includegraphics[width=0.2\linewidth]{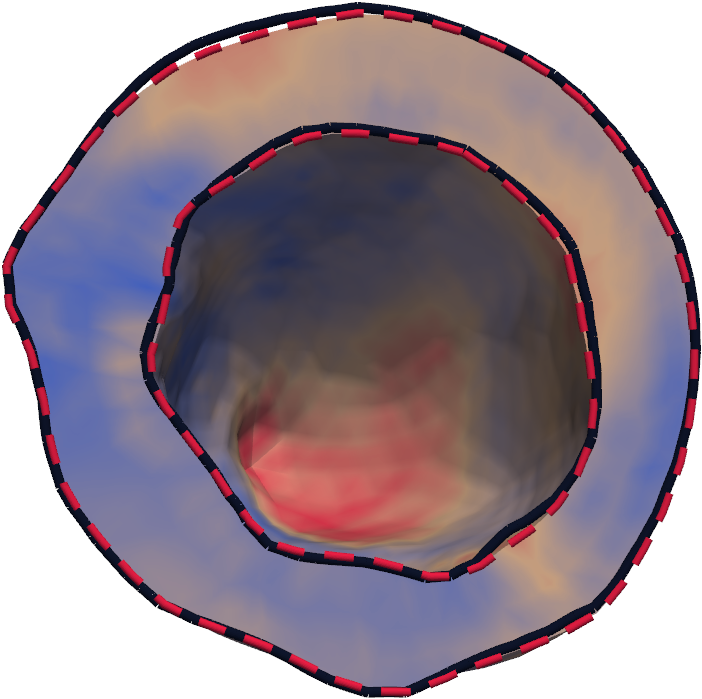}}\hfill
    \subfloat[$\tact$ for $\testM$]{\includegraphics{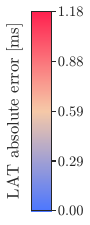}\qquad
                        \includegraphics[width=0.2\linewidth]{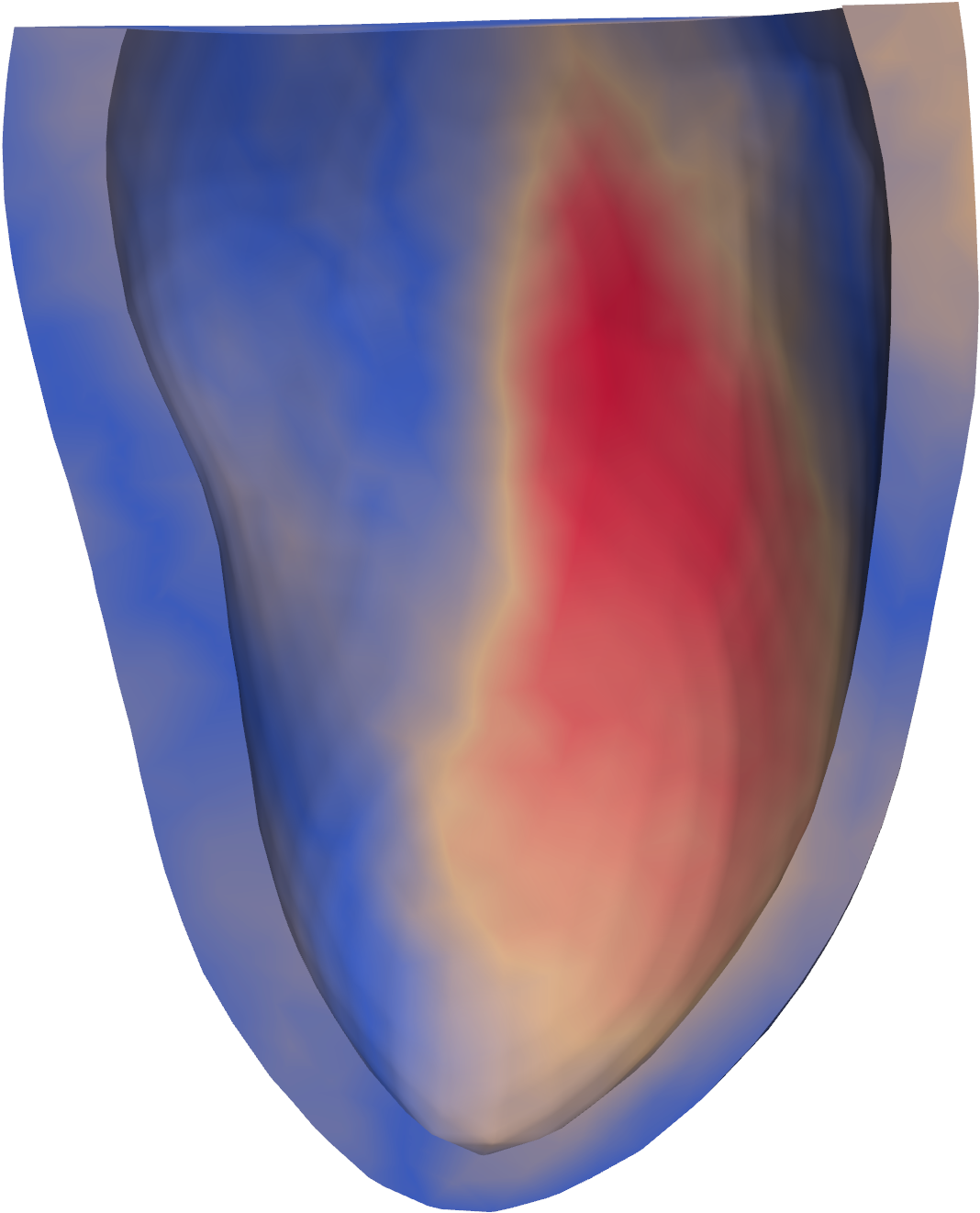}}\\
    \subfloat[$\displ$ for $\testF$ at time $t=$\SI{0.115}{\second}]{\includegraphics{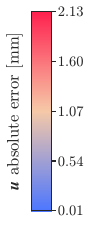}\qquad
                        \includegraphics[width=0.2\linewidth]{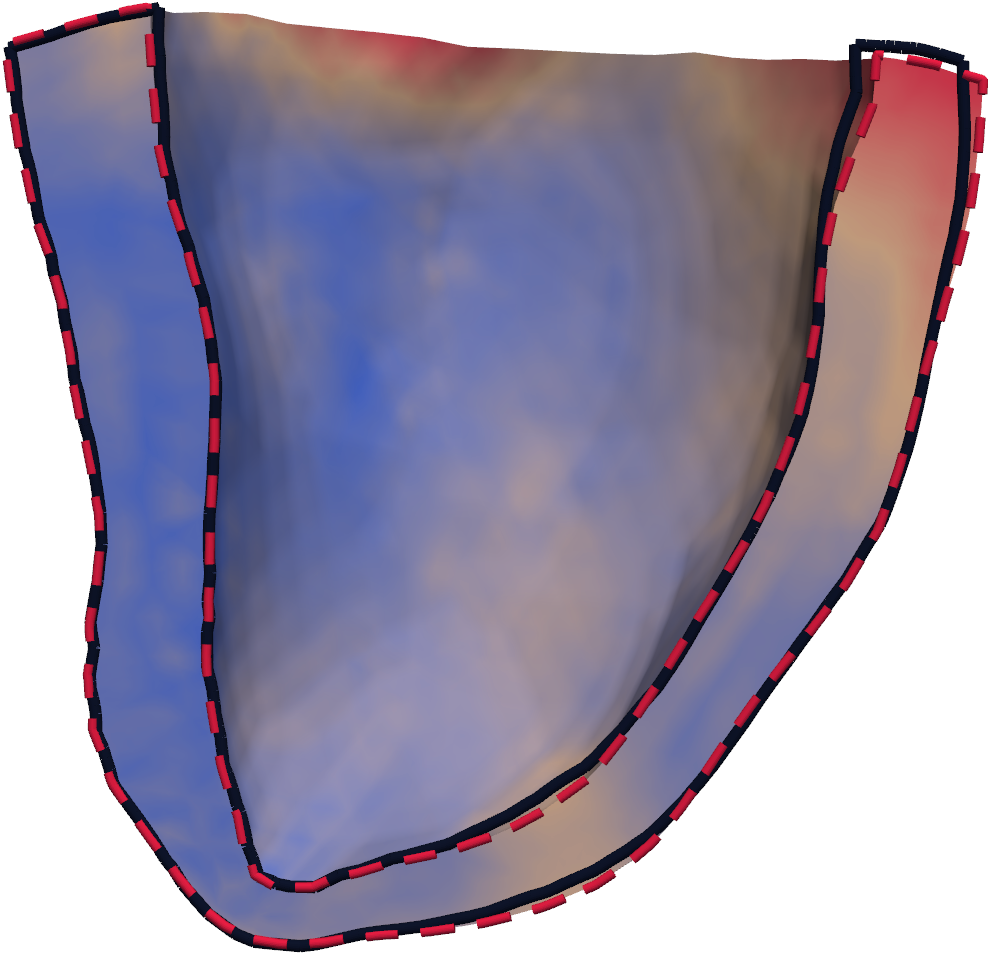}\qquad
                        \includegraphics[width=0.2\linewidth]{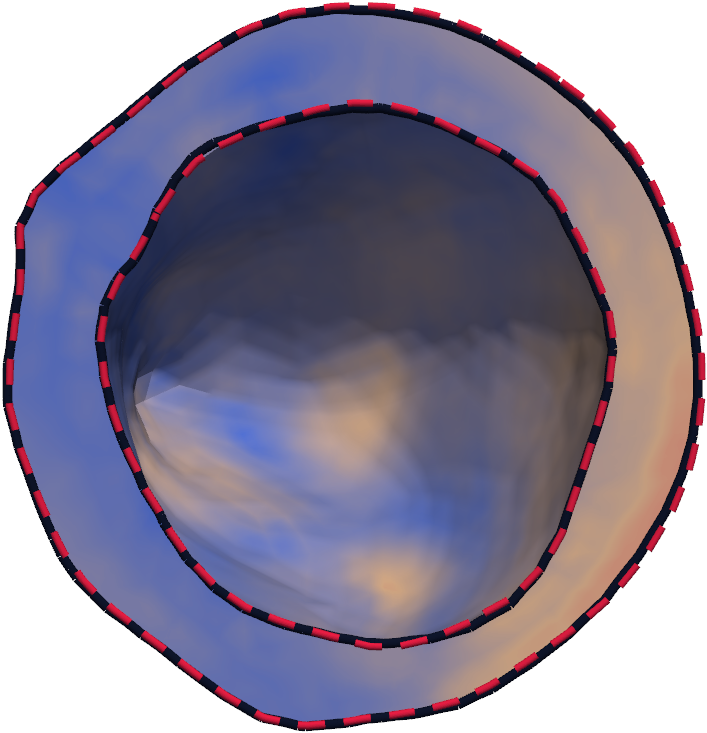}}\hfill
    \subfloat[$\tact$ for $\testF$]{\includegraphics{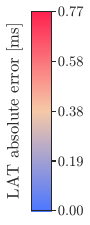}\qquad
                        \includegraphics[width=0.2\linewidth]{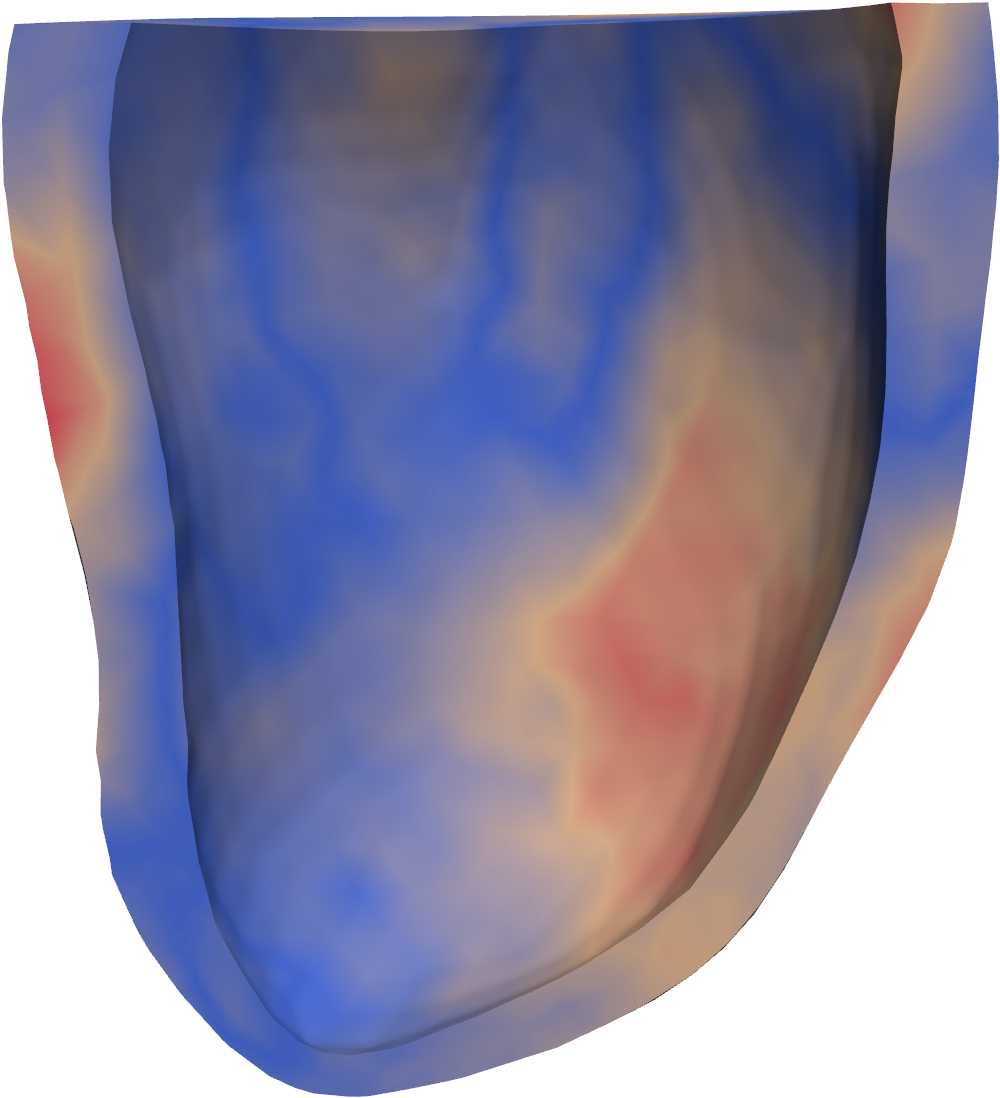}}
    \caption{Qualitative comparison of ROM predictions vs.\ reference solutions on fine meshes for $\testM$ (top) and $\testF$ (bottom): absolute error of the displacement $\displ$ on vertical and horizontal cross-sections, with the reference (solid) and predicted (dashed) contours of the deformed geometry overlaid, and absolute error of the local activation time $\tact$ on a vertical cross-section. The cross-sections pass through the point of maximum error at the time of its peak.}
    \label{fig:test_fields}
\end{figure}

\paragraph{Displacement and local activation time fields}
Figure \ref{fig:test_fields} compares the ROM approximations of $\displ$ and $\tact$ with the reference solutions for both test geometries. The prediction is computed on the coarse meshes and then interpolated into the fine ones, to provide a fair comparison with the original outputs of the high-fidelity EM simulations. For the displacement, we show a vertical and a horizontal cut of the mesh, deformed according to the predicted $\displ$ and colored by the pointwise error. The predicted (dashed) and reference (solid) contours show an almost complete overlap, demonstrating excellent agreement in the reconstructed deformation. The largest errors are confined to the basal region in both geometries, with an additional localized endocardial hotspot in the horizontal slice of $\testM$. For $\tact$, errors remain spatially localized: $\testM$ exhibits a narrow mid-wall band of increased error, while $\testF$ shows only a few isolated regions of moderate discrepancy.

Panel (c) of Figure \ref{fig:final_test_errors} shows the geometric, surrogate and total errors in the displacement and local activation time fields for the two held-out test geometries. The errors are computed only on the fine meshes since the corresponding values on the coarse meshes are nearly identical. The surrogate errors are consistent with those obtained on the synthetic test set, shown in panel (c) of Figure \ref{fig:synthetic_errors}, indicating that the ROM generalizes to the SSM reconstructions of real anatomies as it does to synthetic shapes. For both fields and both geometries, however, the geometric error exceeds the surrogate one: for $\displ$, it is two to three times larger, while for $\tact$ it is more than three times larger for $\testM$ and about twice for $\testF$. As a result, the total $\lduerel$, below 7\% for $\displ$ and below 1.3\% for $\tact$ in both geometries, remains closer to the geometric contribution than to the sum of the two. The surrogate therefore adds only a limited amount of error on top of that introduced by the SSM approximation, which is the main limitation to the accuracy of the complete pipeline on these geometries.

\subsection{Global sensitivity analysis}\label{sec:res-gsa}

The surrogate models make it possible to perform analyses that require a large number of model evaluations and would be prohibitive with the FOM, such as a GSA. We perform a variance-based GSA with Sobol indices, estimated with Saltelli sampling \cite{saltelli2002, saltelli2008} from $2^{12}$ base samples of the 26-dimensional parameter space $\param = \transp{(\transp{\bm\xi}, s)}$. As outputs, we consider the six LV biomarkers, the $\tat$, and the mitral annular plane systolic excursion (MAPSE), defined as the maximum displacement of the basal plane towards the apex along the long axis during systole. The first-order Sobol index $S_1$ quantifies the fraction of the variance of an output explained by each input alone, while the total-order index $S_T$ also includes the contribution of its interactions with the other inputs. Since $S_1$ and $S_T$ differ by at most 0.02, within the confidence intervals of the estimates, and the first-order indices sum to 0.97–1.00 for all outputs, interactions are negligible and we report only $S_1$.

\begin{figure}[h!]
    \centering
    \includegraphics{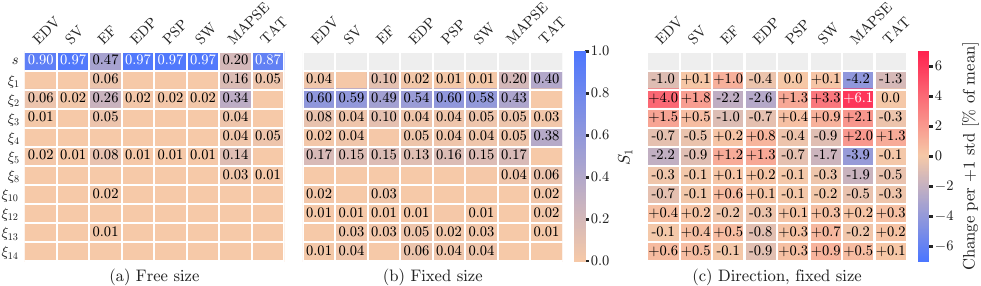}
    \caption{GSA of the LV biomarkers, MAPSE and TAT with respect to the SSM parameters. Rows: scaling factor $s$ and coefficients $\xi_k$ of the SSM modes. (a) $S_1$ with free size; (b) $S_1$ with $s$ fixed at the mean of the 200 synthetic geometries; (c) change of each output, in percent of its mean, per one-standard-deviation increase of each mode, at fixed size. Only modes with $S_1 \geq 0.01$ for at least one output are shown, and indices below 0.01 are omitted.}
    \label{fig:gsa}
\end{figure}

Figure \ref{fig:gsa} summarizes the results. 
Panel (a) shows that the size of the LV dominates the response: the scaling factor $s$ explains at least 87\% of the variance of all outputs except EF and MAPSE, for which the shape modes, mainly 1, 2 and 5, also play a significant role. To isolate the effect of the shape, we repeat the analysis with $s$ fixed at the cohort mean, shown in panel (b). In this case, modes 2 and 5 dominate all outputs except TAT, followed by modes 1 and 3, while MAPSE is also strongly influenced by mode 1. In contrast, $\tat$ depends primarily on modes 1 and 4. Despite their smaller contributions, higher-order modes with low geometric variance, such as modes 8, 10, 12, 13, and 14, still have a non-negligible influence on the outputs.
Panel (c) shows the direction of these effects, as the change of each output, in percent of its mean, per one standard deviation increase of each mode at fixed size. Increasing mode 2 increases all outputs except EF and EDP, which decrease, and $\tat$, which is unaffected. Mode 5 has the opposite effect on all outputs.

We now translate the mode-based analysis into a description in terms of clinically measurable quantities. The GSA shows that, besides the size of the LV, the outputs are mainly driven by modes 1, 2 and 5. As shown in Figure \ref{fig:pca_res} and Table \ref{tab:ssm_modes}, mode 1 controls the elongation of the LV, whereas modes 2 and 5 trade wall thickness for cavity volume. This suggests that a few global anatomical quantities, in particular the cavity and myocardial volumes, may be sufficient to explain most of the effect of the geometry on the outputs. To test this hypothesis, we fit linear regression models that predict each output from progressively less information on the geometry:
\begin{enumerate*}[label=(\arabic*)]
    \item the SSM parameters $\param$;
    \item the four LV anatomical indices introduced in Section \ref{sec:res-ssm}, i.e., myocardial volume, cavity volume, wall thickness and long-axis length;
    \item the cavity and myocardial volumes;
    \item the cavity volume alone.
\end{enumerate*}
The models are trained on the FOM simulations of the 200 synthetic geometries, with the scaling factor $s$ free, and evaluated by ten-fold cross-validation, so that the coefficient of determination $R^2$ measures the fraction of the output variance explained on geometries not used for fitting. Table \ref{tab:gsa-r2} reports the results. 
The first two rows show that both the SSM parameters $\param$ and the four LV anatomical indices contain enough information to describe all outputs, with $R^2 \geq 0.88$ in all cases and close to 1 for most of them. Restricting the inputs to the cavity and myocardial volumes still yields $R^2 \geq 0.85$, so that these two quantities alone are already good descriptors of the effect of the geometry, consistently with the dominant role of modes 2 and 5. The cavity volume alone is sufficient for EDV, SV, EDP, PSP and SW ($R^2 \geq 0.96$), and gives $R^2 = 0.80$ for $\tat$. For EF and MAPSE, instead, it is not sufficient: EF also depends on the amount of myocardium relative to the cavity, while MAPSE depends on finer shape features, which only the full set of SSM parameters captures ($R^2 = 0.95$).

\begin{table}[h!]
    \centering
    \begin{NiceTabular}{lcccccccc}
        \CodeBefore
          \columncolor{tabshade}{2,4,6,8}
        \Body
        \toprule
        \bf Inputs & {\bf EDV} & {\bf SV} & {\bf EF} & {\bf EDP} & {\bf PSP} & {\bf SW} & {\bf MAPSE} & {$\boldsymbol\tat$} \\
        \midrule
        SSM parameters $\param$       & 0.99 & 1.00 & 0.99 & 1.00 & 1.00 & 0.99 & 0.95 & 1.00 \\\faintline
        Four LV anatomical indices               & 1.00 & 0.99 & 0.96 & 0.99 & 0.99 & 0.99 & 0.88 & 0.88 \\\faintline
        Cavity and myocardial volumes & 1.00 & 0.99 & 0.95 & 0.99 & 0.99 & 0.99 & 0.86 & 0.85 \\\faintline
        Cavity volume                 & 1.00 & 0.97 & 0.76 & 0.96 & 0.97 & 0.97 & 0.45 & 0.80 \\
        \bottomrule
    \end{NiceTabular}
    \caption{Cross-validated $R^2$ of linear regression models predicting each output from progressively less information on the LV geometry, on the FOM simulations of the 200 synthetic geometries.}
    \label{tab:gsa-r2}
\end{table}

\subsection{Computational performance}\label{sec:res-computational-time}
The \surrogate{} proposed in this work is designed to drastically reduce the computational cost associated with EM simulations. The most computationally demanding stage of the workflow is the generation of the high-fidelity solutions used to train the surrogate. The training database consists of 200 high-fidelity simulations, each requiring approximately \SI{5}{\hour} of computation on 555 cores for five beats (approximately 2800 core-hours) of MareNostrum 5 (MN5) \cite{mn5}, for a total of approximately \num{5.5e5} core-hours. Each simulation involves approximately 1M degrees of freedom (DoFs) for EP and 390k DoFs for mechanics, on two tetrahedral meshes composed of around 5.5M and 700k elements, respectively (see Table \ref{tab:mesh_detail}). 
By running multiple simulations concurrently, the full dataset was generated in about 10 days (approximately 42 days if run sequentially). In contrast, the surrogate is trained and evaluated on a single workstation (see Section \ref{sec:met-em} for the hardware details).

\begin{figure}[h!]
    \centering
    \includegraphics[width=\linewidth]{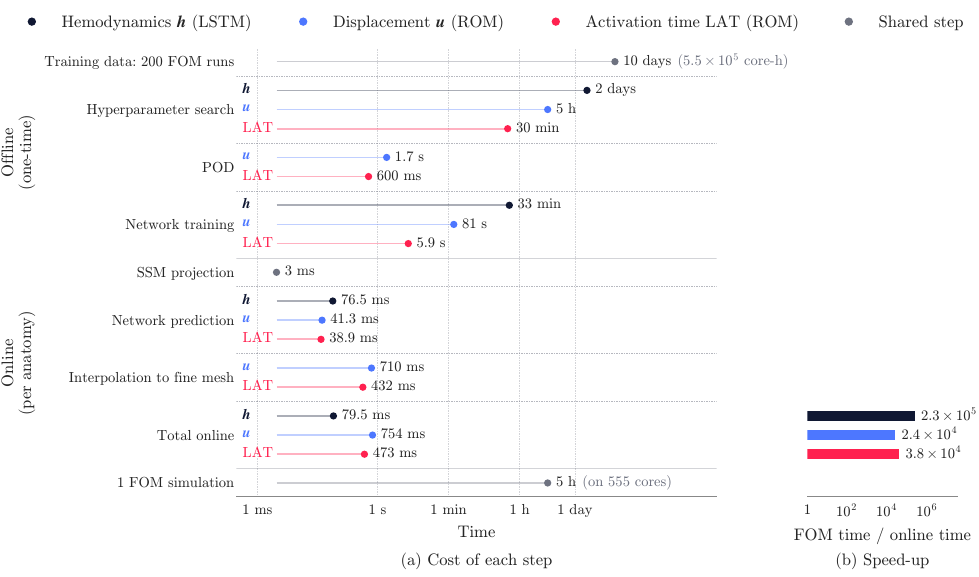}
    \caption{Summary of the computational costs of each phase of the methodology proposed in this work (a) and the speed-up obtained (b).}
    \label{fig:computational_cost}
\end{figure}

Figure \ref{fig:computational_cost} summarizes the computational cost of the different stages of the surrogate modeling pipeline and reports the corresponding speed-ups. For all quantities of interest, predictions are obtained in less than a second, resulting in speed-ups of four to five orders of magnitude with respect to a full EM simulation. These speed-ups compare the wall-clock time of a simulation executed on 555 high-performance computing (HPC) cores with the inference time on a single workstation. 

\section{Discussion}

\paragraph{Summary}
In this work, we introduced a \surrogate{} for fast and accurate predictions of cardiac EM that account for anatomical variability. This variability is represented through an SSM, which provides a compact parametrization of the geometric differences across a population of LVs and supplies the inputs of the surrogate. Using this SSM, we generated a cohort of 200 synthetic LV anatomies and ran high-fidelity 3D--0D electromechanical-hemodynamic simulations \cite{casoni2026BMM,santiago2018} with the finite element solver Alya-Alamak. The surrogate combines two complementary data-driven techniques: an LSTM network for the time-dependent hemodynamic outputs and ROMs for the displacement and local activation time fields.

\paragraph{The role of geometry in cardiac function}
Most surrogate models of cardiac EP and EM are designed to predict the effect of physical parameters on cardiac outputs for a fixed anatomy \cite{cicci2023ME, cicci2024IJNMBE, regazzoni2022CMAME}. However, anatomy plays a key role both in patient-specific models and in the generation of virtual populations.
Rodero et al.~\cite{rodero2021PLOS} showed that anatomical differences among healthy hearts can have a greater impact on simulated cardiac function than moderate variations in model parameters, highlighting the importance of considering geometry alongside model parameters.
Surrogate models that incorporate anatomical variability have followed two main strategies: representing the geometry through a low-dimensional parametrization, such as the modes of an SSM, which serves as input to the surrogate \cite{martinez2026CMAME, buoso2021personalising, fan2025LV, carrara2026NPJ}, or learning directly on the computational mesh with GNNs \cite{pfaff2021ICLR}, which in cardiac applications are typically complemented by global shape descriptors \cite{dalton2022CMAME, shi2026JCP}.

This work follows the first strategy and places anatomy at the center of the analysis of a 3D--0D EM-hemodynamic model.  Since all physical parameters are kept fixed, the differences in cardiac function arise solely from the geometry. This allows us to isolate and quantify the impact of geometry on the simulated outputs, which we did through a GSA. This separation is relevant for patient-specific model calibration and validation, where the discrepancy between simulated and clinical data arises from both anatomical and physical parameters, and isolating the contribution of anatomy helps to attribute this discrepancy to its sources.

\paragraph{GSA on the anatomy}
Because the surrogate inputs are the modes of the SSM, each input has a direct geometric interpretation, which makes it possible to attribute variations in the outputs to specific features of the anatomy. The GSA quantifies the influence of anatomy on key quantities of interest such as left ventricular EDV, SV, EF, EDP, PSP, SW, MAPSE and TAT. The LV size is the dominant factor for most outputs, whereas EF and MAPSE show a greater sensitivity to shape variations.

Fixing the size in the GSA isolates the contribution of the shape itself: in this case, the outputs are dominated by modes 1–5, with smaller contributions of higher-order modes, such as modes 13 and 14 for EDP and mode 8 for TAT. The modes that drive the outputs are those that change the balance between wall thickness and cavity volume (modes 2 and 5) and the elongation of the ventricle (mode 1). Interestingly, these modes affect EF and MAPSE in opposite directions: geometries with thicker walls and smaller cavities exhibit a higher EF but a lower MAPSE, although contractility, material properties and circulation are identical.
This finding is in line with Stokke et al.~\cite{stokke2017JACC}, who demonstrated the influence of ventricular geometry on the relationship between EF and longitudinal and circumferential myocardial shortening. Our results further show that anatomical variability alone can produce opposite changes in EF and MAPSE, even when all physical model parameters are held constant. 
These results are consistent with Rodero et al.~\cite{rodero2021PLOS}, who also found that size is highly relevant for the simulated cardiac function and that the modes explaining most of the anatomical variance do not necessarily have the greatest impact on cardiac function. In our study, mode 5 is among those with the strongest effects on LV biomarkers at fixed size, despite explaining less shape variance (7\%) than modes 3 and 4, whose effects are smaller. 

Our regression analysis shows that cavity and myocardial volumes, both measurable by CMR, explain most of the anatomy-driven variability in the simulated outputs. These measurements could therefore help anticipate the effects of anatomical variability, for instance when generating geometries for virtual cohorts. MAPSE is the main exception, as it depends on finer shape features captured by the full SSM parametrization. We note that these findings are limited to healthy anatomies with fixed physical parameters.

\paragraph{Computational cost}
The construction of the framework was computationally demanding: the 200 simulations required about \num{5.5e5} core-hours on the MN5 cluster of the Barcelona Supercomputing Center \cite{mn5}. Once trained, however, the surrogates reconstruct all outputs in less than one second on a single workstation, compared with about five hours on 555 cores for a high-fidelity simulation, i.e., a speed-up of four to five orders of magnitude.

This one-time cost is quickly amortized. Since surrogate evaluations are computationally inexpensive, the offline investment is offset after about as many evaluations as the training dataset (200), neglecting the comparatively small training and inference costs. The GSA performed in this study required \num{114688} evaluations with free size and \num{110592} with fixed size, i.e., more than \num{2.2e5} in total, which the surrogates completed in less than a minute each on a single GPU. With the FOM, the same analysis would have required about \num{6e8} core-hours, more than a thousand times the cost of the training dataset.

The cost of the training data also motivated the design of the surrogates. Compressing both the inputs, through the SSM (26 parameters), and the outputs, through POD (50 and 15 modes), made it possible to train the surrogates of the full coupled EM response with 180 simulations. Mesh-based GNN emulators of cardiac mechanics have so far been trained in settings where each simulation is considerably cheaper, such as passive inflation problems requiring one to two minutes per simulation, using about 3000 LV geometries \cite{dalton2022CMAME} and 5000 biventricular meshes \cite{shi2026JCP}. At about 2800 core-hours per simulation, datasets of that size would not be affordable for the coupled model considered here, and how the two approaches compare for a given training budget remains to be investigated. GNNs are therefore a complementary option, particularly attractive when the high-fidelity model is less expensive or when the anatomies of interest fall outside the shape space of a given SSM, since they operate directly on the mesh without requiring an explicit shape parametrization.

Access to resources of the scale needed for the training data is typically granted through competitive allocations and remains out of reach for many research groups, which highlights the importance of democratizing HPC resources \cite{samuel2022JBDAI, kremer2023ethical}. In this respect, surrogate modeling offers a way to share the benefits of HPC: the computational cost is concentrated in a single offline phase, after which the models run on a standard workstation, making predictions that approximate high-fidelity simulations accessible without direct access to large-scale computing infrastructures.

\paragraph{Decomposition of error sources}
The methodology proposed in this work places particular emphasis on distinguishing the different sources of error. The approximation of LV geometries through the SSM allows the geometric error to be isolated. On the synthetic geometries, the hemodynamic surrogate predictions depend solely on the LSTM, whereas the ROMs for displacement and local activation time allow us to distinguish between the POD reduction (projection error) and ResFC approximation (prediction error). On the real anatomies, the interpolation from the coarse to the fine mesh adds a further, small contribution. Identifying and quantifying the different error contributions is particularly relevant in the context of verification, validation, and uncertainty quantification (VVUQ) \cite{VV40}. While a complete VVUQ assessment would require considering additional sources of error and uncertainty, this work focuses on quantifying those introduced by the pipeline: SSM projection, POD truncation, regression of modal coefficients, and mesh interpolation. The surrogate models have been verified against the FOM on both unseen synthetic geometries, to assess their generalization capabilities, and real anatomies excluded from SSM training. The latter represents the most comprehensive test, accounting for all sources of error introduced by the pipeline, and is therefore consistent with the type of error analysis required in VVUQ. 

This decomposition provides useful insights into the accuracy of the framework. First, the geometric error dominates on real anatomies, suggesting that improving the SSM would be more beneficial than further refining the surrogate. Second, individual error contributions may partially compensate each other, as observed for the LA of the female anatomy of the held-out test set, highlighting the importance of assessing the total error alongside its components. The impact depends on the quantity of interest: the total nRMSE reaches about 7\% for the LA volume time series but remains below 2.4\% for all LV biomarkers. The relevance of these errors should ultimately be assessed in relation to the intended context of use \cite{VV40}, including the variability of the corresponding clinical measurements.

\paragraph{Limitations and future directions}
The proposed framework has some limitations. First, only the LV is modeled in 3D, so that interventricular interactions and right-ventricular mechanics are not captured. A natural next step is a biventricular model, which introduces the essential coupling between the two ventricles while keeping the problem tractable, before considering a four-chamber extension.

Second, the SSM is constructed from only 33 healthy anatomies, limiting its ability to capture the full anatomical variability of the healthy population and excluding pathological geometries outside the represented shape space. Although geometric approximation was the dominant source of error on the real test anatomies, the mean reconstruction error was only \SI{0.71}{\milli\metre} and \SI{0.75}{\milli\metre}, comparable in magnitude to the inter-observer variability reported for manual cardiac MRI segmentation \cite[Table 3]{bai2018JCMR}. This comparison also highlights the uncertainty inherent in the reference meshes themselves. Expanding the SSM training cohort could improve anatomical coverage and reduce geometric errors, although changes to the shape parametrization would require adapting the surrogate models. Evaluation on only two real anatomies limits the assessment of generalization, motivating broader testing in future work.

Third, two simplifications of the high-fidelity model may affect the results. For computational reasons, the simulations were limited to five heartbeats: although the LV volumes and peak pressure varied by less than 1.1\% between the last two beats, the slower compartments of the circulation, such as the LA, did not fully reach a periodic steady state, which may contribute to the lower accuracy of the LA predictions. Moreover, the geometries are used as the stress-free reference configuration, without an algorithm to recover the unloaded state of the ventricle \cite{Regazzoni2022JCP}; this affects the displacement field and the end-diastolic volume, and through the coupling with the circulation, the other hemodynamic outputs. Both aspects would increase the cost of each simulation, and their effect on the accuracy of the surrogates remains to be assessed.

Fourth, the framework is deterministic and does not provide estimates of predictive uncertainty. Although the error decomposition discussed above helps identify and quantify the different sources of approximation error, it does not provide a measure of uncertainty for individual predictions. For clinical applications, integrating uncertainty quantification will be essential to assess prediction reliability and identify potential failure modes.

A natural extension of this work is the inclusion of the physical parameters of the EM model, such as conductivities, activation sites, passive and active material properties, and circulation parameters, as additional inputs of the surrogates. Combining anatomical and functional variability would extend the framework to the study of pathological conditions and pharmacological interventions, and to patient-specific parameter estimation. Since this would increase the dimension of the input space and the number of high-fidelity simulations required, it may benefit from nonlinear reduction techniques able to capture a richer variability.

Looking further ahead, surrogates that combine anatomical and functional variability could reduce the cost of the two tasks that currently limit the use of EM models at scale. In model personalization, the large number of forward evaluations required by calibration and uncertainty quantification could be performed with the surrogate, leaving the high-fidelity model for the final verification of the calibrated parameters. In \emph{in silico} clinical trials, virtual cohorts could be built from the anatomies of a target population rather than from a few representative geometries, so that the effect of an intervention, including a pharmacological one, could be evaluated in light of the morphological variability of the patients it is intended for.

\section{Methodology}

\begin{figure}[h!]
    \centering
    \includegraphics[width=\linewidth]{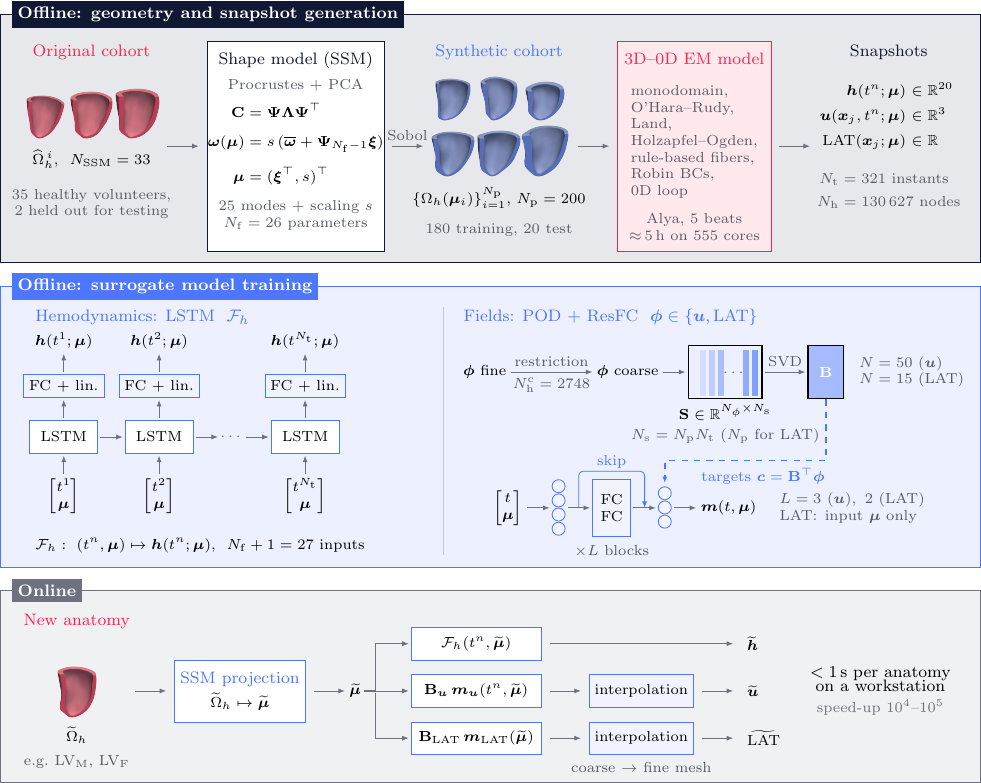}
    \caption{Detailed methodology of the \surrogate. The SSM built on the original cohort generates the synthetic cohort, on which the 3D--0D EM model is solved to obtain the snapshots of the hemodynamic outputs $\emo$, the displacement $\displ$ and the local activation time $\tact$ (top block). These are used to train an LSTM network for $\emo$ and POD-based ROMs with ResFC networks for $\displ$ and $\tact$ (middle block). A new anatomy is projected onto the SSM, and the surrogate predicts all outputs from its parameters $\mutest$, with $\displ$ and $\tact$ interpolated from the coarse to the fine mesh (bottom block).}
    \label{fig:methodology}
\end{figure}

This section describes the details of the methodology used in this work, which is summarized in Figure \ref{fig:methodology}. The top block is described in Sections \ref{sec:met-em}--\ref{sec:met-lv-shapes}, the training of the surrogate models in Sections \ref{sec:met-surrogate}--\ref{sec:tuning}, and the online phase, including the projection of new shapes, in Sections \ref{sec:met-ssm}--\ref{sec:met-surrogate}.

\subsection{Heart computational modeling}\label{sec:met-em}

\begin{figure}[h!]
    \centering
    \includegraphics[width=\linewidth]{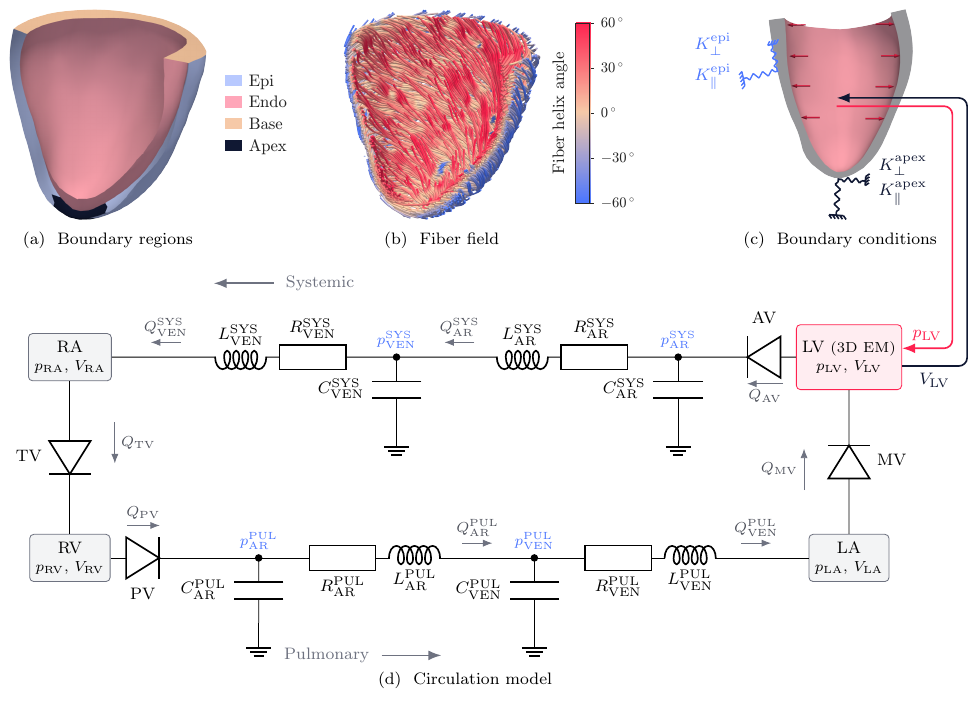}
    \caption{Setup of the 3D-0D EM model on one LV geometry. (a) Boundary regions of the mechanical problem: epicardium, endocardium, base and apex. (b) Fiber field generated with the rule-based method of \cite{doste2019}, colored by the fiber helix angle. (c) Mechanical boundary conditions: normal and tangential springs on the epicardium and on the apex, and LV pressure $p_\mathrm{LV}$ applied on the endocardium. The arrows indicate the coupling with the 0D model through $p_\mathrm{LV}$ and $V_\mathrm{LV}$. (d) 0D closed-loop circulation model, with the pressures, volumes and flows that form the 20 hemodynamic outputs $\emo$.}
    \label{fig:em_setup}
\end{figure}

\paragraph{3D-0D electromechanical-hemodynamic model}
We adopt a 3D-0D electromechanical-hemodynamic model to simulate cardiac function across different anatomies \cite{casoni2026BMM, santiago2018, levrero2020sensitivity, lafortune2012coupled, lo2025multi}, summarized in Figure \ref{fig:em_setup}. The model integrates EP, excitation-contraction coupling, solid mechanics and hemodynamics, describing cardiac activity from the cellular to the organ level. At the cellular scale, we use a modified version of the O'Hara-Rudy model \cite{Ohara2011}, which describes the human ventricular action potential through its formulation of ionic currents, calcium handling and intracellular ion concentrations. We incorporate the fast sodium current refinements of \cite{Passini2016}, which prevent propagation failure in tissue, and the conductance optimization for drug response of \cite{Dutta2017}, while all other parameters take their original values. At the tissue level, the propagation of the transmembrane potential is described by the monodomain equation, with an orthotropic diffusion tensor defined by the diffusion coefficients $D_\mathrm{f}$, $D_\mathrm{s}$ and $D_\mathrm{n}$ along the fiber, sheet and normal directions. The fibers are generated on each mesh with the rule-based method of \cite{doste2019}, see panel (b). Active force generation is described by the human-based excitation-contraction model of Land et al.\ \cite{Land2017}, which links calcium dynamics to active tension. The passive myocardium is modeled as a nearly incompressible, orthotropic hyperelastic material with the Holzapfel-Ogden law \cite{Holzapfel2009}, whose parameters $a$, $b$, $a_\mathrm{f}$, $b_\mathrm{f}$, $a_\mathrm{s}$, $b_\mathrm{s}$, $a_\mathrm{fs}$ and $b_\mathrm{fs}$ characterize the isotropic, fiber, sheet and fiber-sheet contributions, while the bulk modulus $\kappa$ penalizes volume changes. The 3D model of the LV is coupled with a 0D closed-loop circulation model \cite{Regazzoni2022JCP, blanco20103d}, which describes the systemic and pulmonary circulations through arterial and venous RLC compartments, the LA, RA and RV through time-varying elastance models, and the four valves as diodes, see panel (d). For additional details on the model, we refer the reader to \cite{casoni2026BMM}.

All simulations share the same model parameters, so that the differences between simulations arise solely from the geometry. The parameters of the 3D model are reported in Table \ref{tab:em_params}, while those of the 0D circulation model follow \cite{Regazzoni2022JCP}. For the Land model, we use the parameters of \cite{Land2017}, except for the reference tension $T_\mathrm{ref}$, which scales the active tension, and for the Holzapfel-Ogden law we use the parameters of \cite{eriksson2013influence}. The electrical activation is initiated by a transmembrane stimulus current $I_\mathrm{stim}$ of 10~ms duration, applied every $T_\mathrm{HB}=\SI{0.8}{\second}$ to a spherical region of radius \SI{5.1}{\milli\metre} centered at the same apical node in all geometries. Transmural heterogeneity is included by assigning endocardial, mid-myocardial and epicardial cell types across the wall. The initial state of the cellular models is obtained by pacing the coupled O'Hara--Rudy and Land single-cell models to a periodic steady state at the same cycle length, separately for each cell type.  The mechanical problem is completed by boundary conditions on the epicardium, the apex, the endocardium and the base, shown in panels (a) and (c). To model the interaction of the LV with the pericardium and the surrounding tissues, we impose on the epicardium the generalized Robin boundary condition of \cite{Regazzoni2022JCP}, in which the traction is proportional to the displacement through a normal stiffness $K_\perp^\mathrm{epi}$ and a tangential stiffness $K_\parallel^\mathrm{epi}$. Unlike \cite{Regazzoni2022JCP}, we neglect the viscous terms and retain only the elastic ones, as we found they had minimal influence on the computed results. The normal stiffness represents the constraint exerted by the pericardium, while the tangential stiffness, two orders of magnitude smaller, prevents rigid rotations of the ventricle around its long axis without restricting its torsion. The same condition, with stiffnesses $K_\perp^\mathrm{apex}$ and $K_\parallel^\mathrm{apex}$ four times larger than on the epicardium, is imposed on the apical region to limit its displacement. 
On the endocardium, we apply the LV pressure $p_\mathrm{LV}$, determined by enforcing that the cavity volume of the 3D model matches the volume $V_\mathrm{LV}$ of the 0D circulation model~\cite{augustin2021CMAME, Regazzoni2022JCP}. On the base, we impose a homogeneous Neumann condition, so that the base is traction-free. 

Each simulation is run for five heartbeats with a cycle length of $T_\mathrm{HB}$, and outputs are extracted from the final beat. Five heartbeats were simulated, as this was sufficient for LV end-diastolic volume, end-systolic volume and peak pressure to change by less than 1.1\% between consecutive beats.
We denote by $\Omega\subset\R^3$ the computational domain representing the LV anatomy and by $[0,T]$, with $T=T_\mathrm{HB}$, the time interval of the last heartbeat. Among the many space- and time-dependent quantities computed by the model, we retain as high-fidelity targets for the surrogate models: the 20 hemodynamic outputs $\emo:[0,T]\to\R^{20}$, namely the pressures and volumes of the four cardiac chambers, the pressures and flows of the systemic and pulmonary arterial and venous compartments, and the flows through the four valves, shown in Figure \ref{fig:em_setup} (d); the displacement field of the myocardium $\displ:\Omega\times[0,T]\to\R^3$; and the local activation time field $\tact:\Omega\to\R$.

\begin{table}[h!]
    \centering
    \begin{NiceTabular}{lllrl}[cell-space-limits=1pt]
        \CodeBefore
          \columncolor{tabshade}{2,4}
        \Body
        \toprule
        \textbf{Model component} & \textbf{Parameter} & \textbf{Symbol} & \textbf{Value} & \textbf{Unit} \\
        \midrule
        \Block{6-1}{Electrophysiology}
        & Diffusion coefficients (fiber, sheet, normal) & $D_\mathrm{f}$, $D_\mathrm{s}$, $D_\mathrm{n}$ & 0.03, 0.01, 0.01 & \si{\centi\metre\squared\per\milli\second} \\\faintline
        & Membrane capacitance per unit area & $C_\mathrm{m}$ & 1 & \si{\micro\farad\per\centi\metre\squared} \\\faintline
        & Stimulus current & $I_\mathrm{stim}$ & $-80$ & \si{\micro\ampere\per\centi\metre\squared} \\\faintline
        & Stimulus duration & $t_\mathrm{stim}$ & 10 & \si{\milli\second} \\\faintline
        & Radius of the stimulated region & $r_\mathrm{stim}$ & 5.1 & \si{\milli\metre} \\\faintline
        & Heartbeat period & $T_\mathrm{HB}$ & 0.8 & \si{\second} \\
        \hline
        \Block{1-1}{\makecell[l]{Excitation-contraction\\ coupling}}
        & Reference tension & $T_\mathrm{ref}$ & 480 & \si{\kilo\pascal} \\
        \hline
        \Block{5-1}{Passive mechanics}
        & Bulk modulus & $\kappa$ & 3333 & \si{\kilo\pascal} \\\faintline
        & Isotropic stiffness and exponent & $a$, $b$ & 0.333, 9.242 & \si{\kilo\pascal}, -- \\\faintline
        & Fiber stiffness and exponent & $a_\mathrm{f}$, $b_\mathrm{f}$ & 18.535, 15.972 & \si{\kilo\pascal}, -- \\\faintline
        & Sheet stiffness and exponent & $a_\mathrm{s}$, $b_\mathrm{s}$ & 2.564, 10.446 & \si{\kilo\pascal}, -- \\\faintline
        & Fiber-sheet stiffness and exponent & $a_\mathrm{fs}$, $b_\mathrm{fs}$ & 0.417, 11.602 & \si{\kilo\pascal}, -- \\
        \hline
        \Block{2-1}{\makecell[l]{Mechanical\\boundary conditions}}
        & Epicardial normal and tangential stiffness & $K_\perp^\mathrm{epi}$, $K_\parallel^\mathrm{epi}$ & 5, 0.05 & \si{\kilo\pascal\per\milli\metre} \\\faintline
        & Apical normal and tangential stiffness & $K_\perp^\mathrm{apex}$, $K_\parallel^\mathrm{apex}$ & 20, 0.2 & \si{\kilo\pascal\per\milli\metre} \\
        \bottomrule
    \end{NiceTabular}
    
    \caption{Parameters of the 3D EM model, common to all simulations. The parameters of the O'Hara-Rudy and Land models that are not listed take the values of \cite{Ohara2011, Passini2016, Dutta2017} and \cite{Land2017}, respectively. The parameters of the Holzapfel-Ogden law are taken from \cite{eriksson2013influence}.}
    \label{tab:em_params}
\end{table}

\paragraph{Computational framework}
We perform all simulations using Alya-Alamak \cite{Casoni2015, Vazquez2016, santiago2018}, a high-performance finite element simulation engine developed at the Barcelona Supercomputing Center and ELEM Biotech S.L., designed for large-scale coupled multiphysics and multiscale problems. The time step varies from \num{1e-5} to \SI{2e-4}{\second} during the first four heartbeats, with smaller steps during systole and larger steps during diastole, whereas the last heartbeat, from which the outputs are extracted, is simulated with a constant time step of \SI{1e-4}{\second}, so that the outputs are available at uniformly spaced instants. The monodomain and solid mechanics equations are solved implicitly in time, while the O'Hara--Rudy model and the 0D closed-loop circulatory model are integrated explicitly. The coupling uses a multi-mesh approach, in which the electrical and mechanical problems are solved on separate, spatially overlapping meshes, with fields transferred between them by interpolation. The two problems are solved by two coupled instances of the same code, and we use the node barrier of the Dynamic Load Balancing (DLB) library \cite{dlb2014} to let them share the same computational resources: while one code waits for its partner, its processes sleep in the barrier instead of busy-waiting, leaving the cores to the code that is computing.

All high-fidelity simulations are run on the general-purpose partition of MareNostrum 5 at the Barcelona Supercomputing Center, whose compute nodes are equipped with two 56-core Intel Xeon Platinum 8480+ (Sapphire Rapids) processors running at \SI{2.0}{\giga\hertz} and \SI{256}{\giga\byte} of DDR5 memory. For the surrogate models, the POD bases of the ROMs, the LSTM and ResFC networks are implemented in PyTorch \cite{paszke2019pytorch}, with hyperparameters optimized using Optuna \cite{optuna2019}. All surrogate-model computations are performed on a workstation equipped with a 32-core AMD Ryzen Threadripper PRO 5975WX processor, \SI{256}{\giga\byte} of RAM, and an NVIDIA GeForce RTX 3090 GPU with \SI{24}{\giga\byte} of memory.

\paragraph{Mesh details}
We employ three levels of discretization for the LV: a coarse mesh used for surrogate modeling, a fine mechanical mesh on which the quantities of interest are stored, and a finer EP mesh used within the high-fidelity EM simulations. The high-fidelity EM model requires sufficient spatial resolution to accurately capture both myocardial deformation and the propagation of electrical activation. In contrast, surrogate modeling relies on processing a large number of simulation snapshots, making the direct use of the fine-resolution meshes computationally and memory-wise challenging.

\begin{figure}[h!]
    \centering
    \begin{tikzpicture}[baseline=(img.north)]
        \begin{scope}[spy using outlines={rectangle, black, thick, magnification=3, width=3cm, height=3cm}]
            \node (img) {\includegraphics[width=0.3\linewidth]{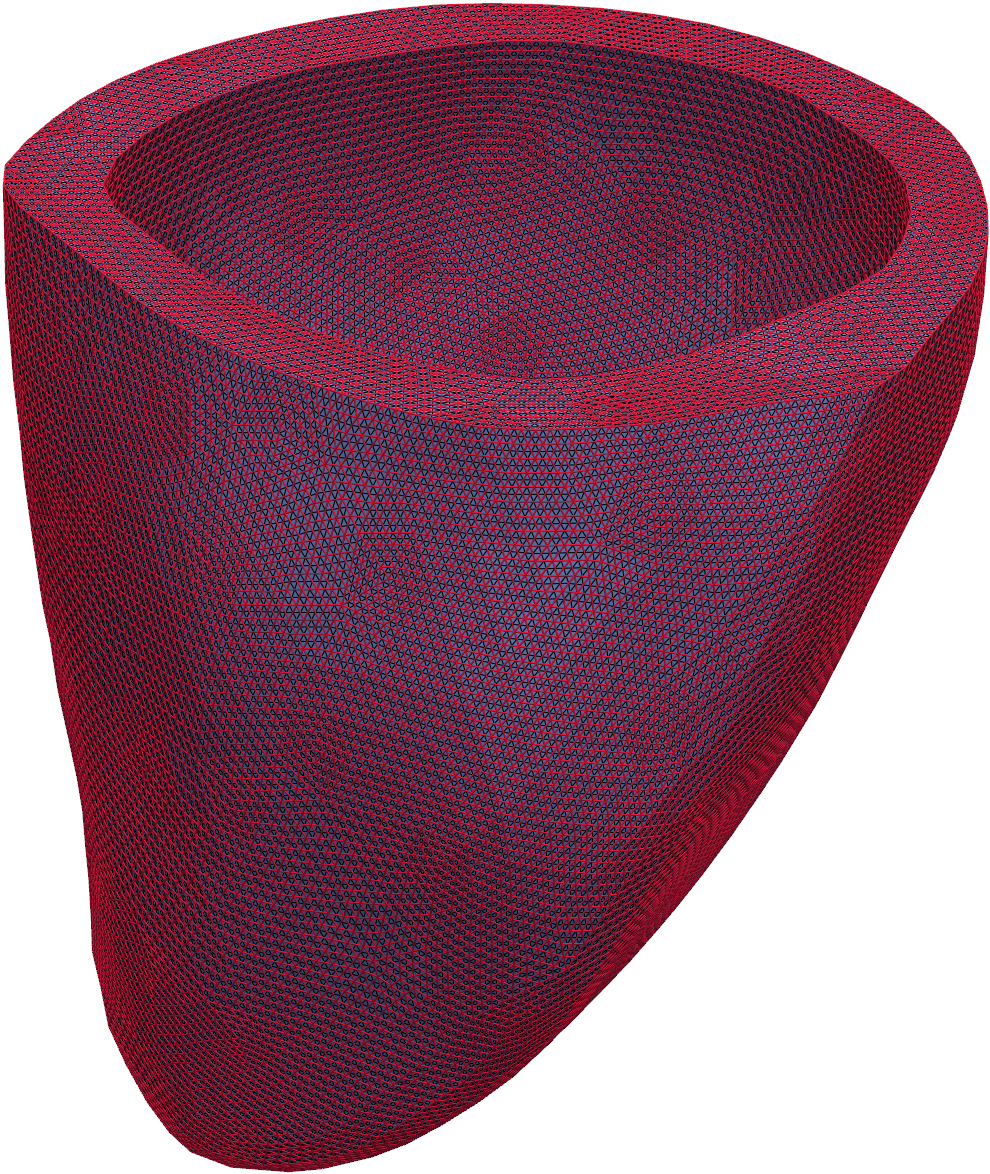}};
            \spy[spy connection path={
                \draw[densely dashed] (tikzspyonnode.south west) -- (tikzspyinnode.north west);
                \draw[densely dashed] (tikzspyonnode.south east) -- (tikzspyinnode.north east);
            }] on (-0.2,-0.6) in node[below] at (0,-3.3);
        \end{scope}
    \end{tikzpicture}
    \hfill
    \begin{tikzpicture}[baseline=(img.north)]
        \begin{scope}[spy using outlines={rectangle, black, thick, magnification=3, width=3cm, height=3cm}]
            \node (img) {\includegraphics[width=0.3\linewidth]{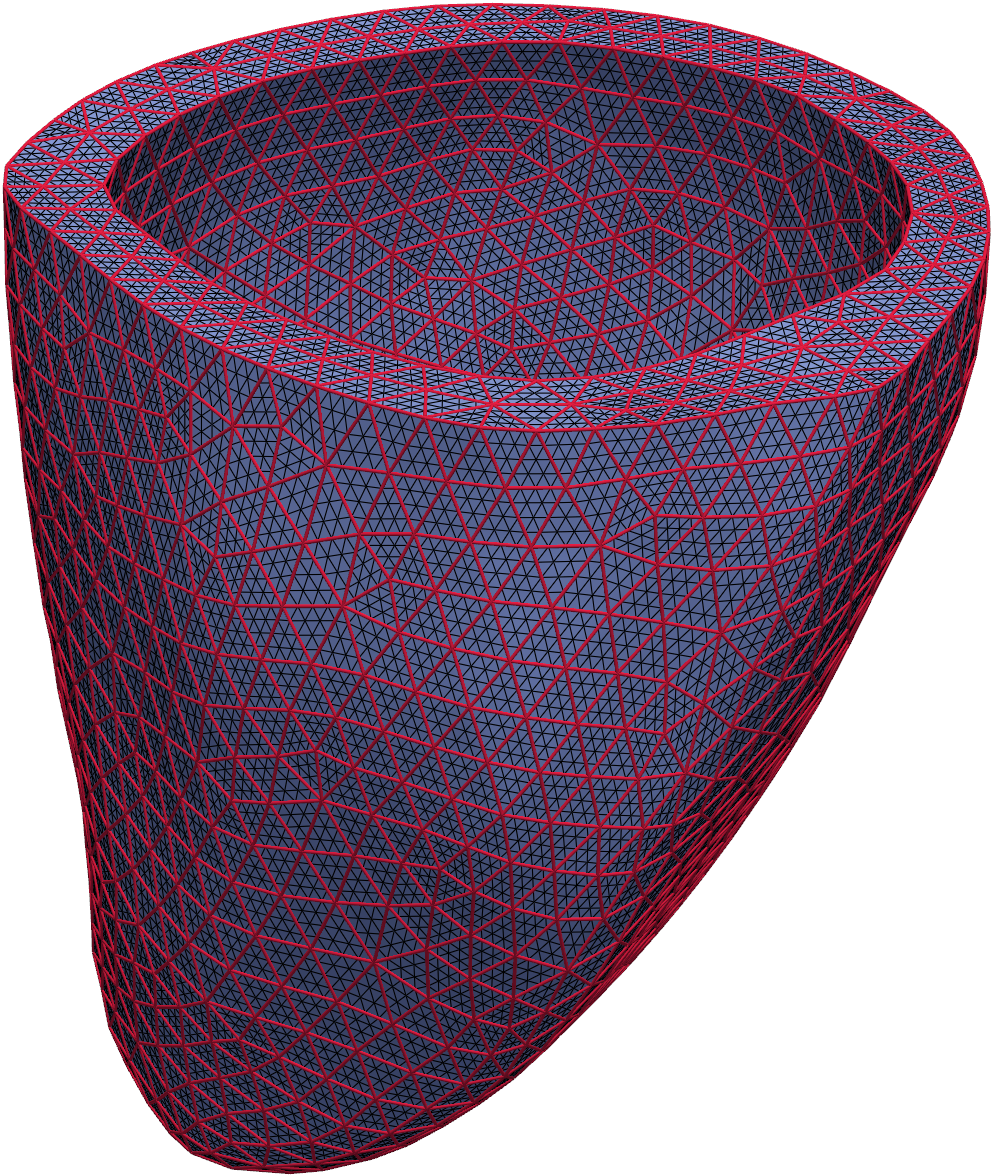}};
            \spy[spy connection path={
                \draw[densely dashed] (tikzspyonnode.south west) -- (tikzspyinnode.north west);
                \draw[densely dashed] (tikzspyonnode.south east) -- (tikzspyinnode.north east);
            }] on (-0.2,-0.6) in node[below] at (0,-3.3);
        \end{scope}
    \end{tikzpicture}
    \hfill
    \raisebox{-\height}{\includegraphics[width=0.3\linewidth]{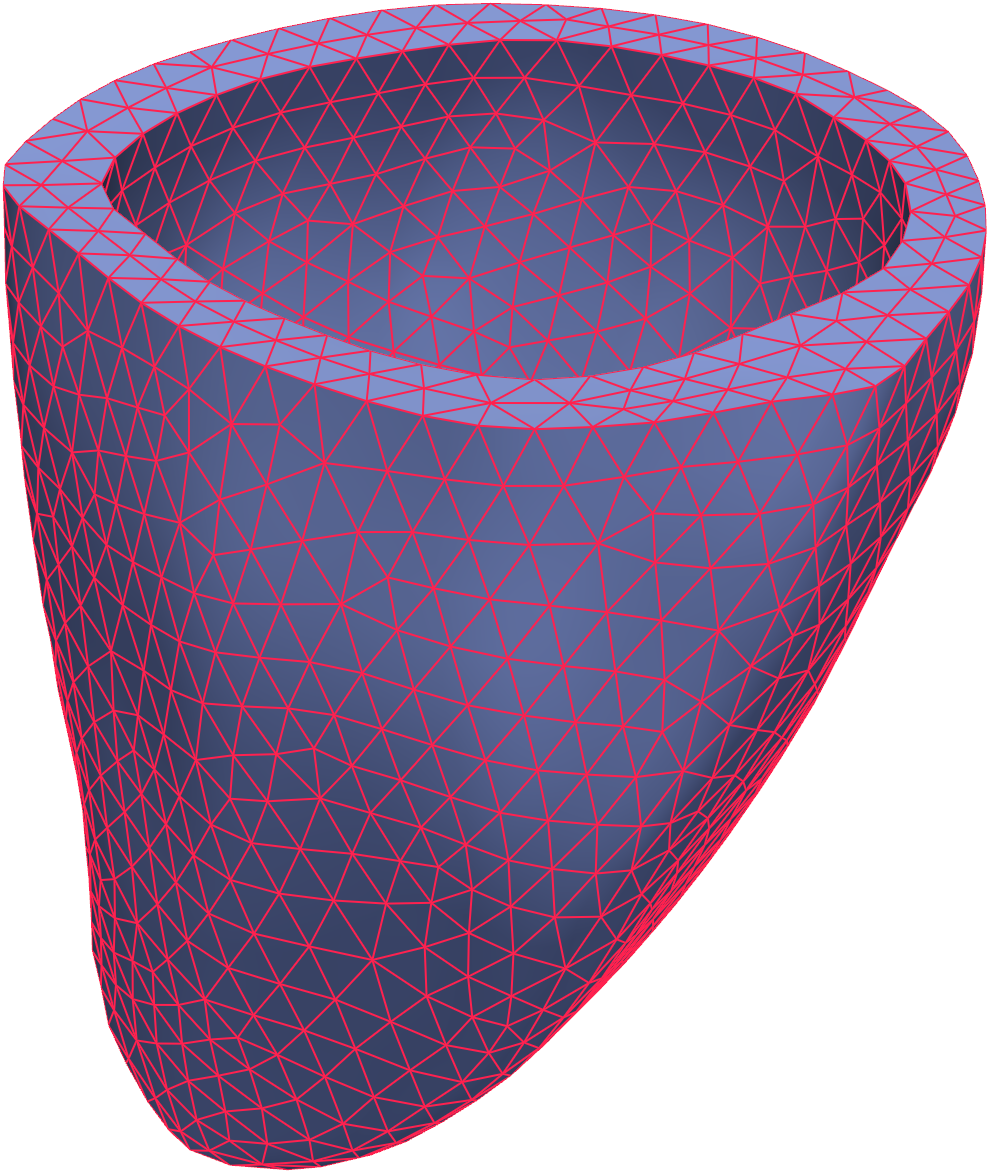}}
    \caption{Nested LV meshes of a representative geometry: finer EP mesh (left), fine mechanical mesh (middle) and coarse mesh (right). Each mesh is obtained by uniform refinement of the next coarser one, whose edges and nodes are highlighted in red in the left and middle panels. The insets magnify a region of the epicardial surface.}
    \label{fig:fine_coarse_meshes}
\end{figure}

The mesh hierarchy is constructed from the coarse mesh through successive uniform refinements. Specifically, each tetrahedron is subdivided into $8^n$ smaller elements, where $n$ denotes the refinement level. We adopt $n=2$ for the mechanical mesh and $n=3$ for the EP mesh, the latter requiring the highest resolution to accurately resolve electrical wavefront propagation. The resulting mesh characteristics and their respective roles are summarized in Table \ref{tab:mesh_detail}. The EP mesh is used during the coupled EM simulations to ensure accurate electromechanical coupling, thus all quantities of interest are ultimately stored on the fine mechanical mesh. The SSM is built on the coarse mesh, and all synthetic anatomies are generated at this resolution before refinement. Because the refinement is purely geometric and performed through uniform tetrahedral subdivision, the resulting fine meshes preserve the same piecewise-planar surface representation of the coarse mesh. Figure \ref{fig:fine_coarse_meshes} shows an example of the nested meshes for one LV geometry, in which the nodes and edges of each mesh lie on the next finer one.
\begin{table}[h!]
    \centering
    \begin{NiceTabular}{lccrr}
        \CodeBefore
          \columncolor{tabshade}{2,4}
        \Body
        \toprule
        \Block{2-1}{\textbf{Mesh}} & \Block{2-1}{\textbf{Application}} & \Block{1-1}{\textbf{Cell length}} & \Block{2-1}{\textbf{\# Points}} & \Block{2-1}{\textbf{\# Cells}}\\
         & & \bf [mm] & &\\\midrule
         Coarse & \multicolumn{1}{l}{Surrogate models training} & 4.0 & 2748 & \num{10897}\\\faintline
         Fine & \multicolumn{1}{l}{High-fidelity mechanics} & 1.0 & \num{130627} & \num{697408}\\\faintline
         Finer & \multicolumn{1}{l}{High-fidelity electrophysiology} & 0.5 & \num{987109} & \num{5579264}\\\bottomrule
    \end{NiceTabular}
    \caption{Characteristics of the LV meshes used in this study.}
    \label{tab:mesh_detail}
\end{table}

\paragraph{Coarsening and refining}
Since the fine mechanical mesh is obtained by uniformly refining the coarse mesh, all coarse nodes are also present in the fine mesh. Therefore, transferring high-fidelity solutions from the fine mesh to the coarse one is straightforward: the field values at the coarse nodes are simply extracted from the fine mesh solution. This restriction preserves the displacement at the coarse mesh nodes but does not retain the additional spatial information provided by the fine mesh nodes. To verify that this does not alter the volumetric behavior of the nearly incompressible myocardium, we compared the fine FOM displacement with the ROM prediction on the coarse mesh, which includes both the restriction and the ROM approximation, for the SSM meshes of the two held-out test geometries ($\testM$ and $\testF$): over the whole heartbeat, the deformed myocardial volume differs by less than 0.7\%.
Conversely, ROM predictions are computed on the coarse mesh and must be transferred back to the fine mesh for comparison with the high-fidelity simulations. Each fine node is associated with the coarse tetrahedron from which it originates during refinement, and its value is obtained by linear interpolation of the values at the vertices of that tetrahedron. Because all meshes share the same topology and differ only through uniform refinement, the interpolation pattern is identical for all geometries and can therefore be precomputed once.

\paragraph{LV biomarkers}
Although the present study relies exclusively on simulated data, the generated pressure-volume (PV) loops enable the computation of several LV biomarkers commonly used to characterize cardiac function in both clinical and computational settings. These quantities provide a compact physiological interpretation of the simulated electromechanical response and allow us to assess whether the proposed surrogate models preserve clinically relevant cardiac indices.
\begin{itemize}
    \item End-diastolic volume (EDV): the LV volume at the end of diastole.
    \item Stroke volume (SV): the volume of blood ejected during one heartbeat, defined as $\mathrm{SV}=\mathrm{EDV}-\mathrm{ESV}$, where ESV is the end-systolic volume.
    \item Ejection fraction (EF): the fraction of end-diastolic blood volume ejected during systole, defined as $\mathrm{EF}=\text{SV}/\text{EDV}\times 100\%$.
    \item End-diastolic pressure (EDP): the LV pressure at the end of diastole.
    \item Peak systolic pressure (PSP): the maximum LV pressure attained during the cardiac cycle.
    \item Stroke work (SW): the mechanical work performed by the ventricle during one heartbeat, computed as the area enclosed by the PV loop.
\end{itemize}

\paragraph{Deformation and activation indices}
In addition to the LV biomarkers, we consider two indices derived from the displacement and local activation time fields:
\begin{itemize}
    \item Mitral annular plane systolic excursion (MAPSE): the maximum displacement of the basal plane towards the apex along the long axis, i.e., the normal to the basal plane, with respect to end-diastole.
    \item Total activation time (TAT): the time required to activate the whole LV, defined as the maximum of the local activation time field.
\end{itemize}

\subsection{LV shapes generation}\label{sec:met-lv-shapes}
\subsubsection{Original LV cohort}
The original data consists of cardiac magnetic resonance (CMR) images collected from 35 healthy volunteers, 19 male and 16 female, 22-56 years old, with no known cardiovascular disease, acquired with informed consent as part of a study approved by the ethics committee of the Universitat Autònoma de Barcelona, with the reference number CEEAH 6471. For each subject, the biventricular contours are manually segmented from the end-diastolic frames of the cine CMR images, and used to deform a reference biventricular geometry extracted from ex vivo CMR data available in the Atlas of Human Cardiac Anatomy \cite{atlasVHA}. The procedure relies on a mesh morphing algorithm similar to classical free-form deformation approaches \cite{sederberg1986, bijar2016ABE}, based on B-spline deformations. The B-spline deformations are obtained by attracting anatomically corresponding regions, namely the epicardium, the LV and RV endocardial walls. 
The morphing is thus formulated as an optimization problem that balances surface-to-surface distance against regularization energy. The resulting meshes share the same topology and the same element-wise anatomical labels, which identify the LV, the RV, the epicardium, and the base (i.e., the region adjacent to the valves).
From each morphed biventricular mesh, the LV is isolated by retaining the LV-labelled elements and truncating the geometry at the interface with the base region, which defines the basal plane.

\paragraph{LV anatomical indices}
The LV geometries are characterized by four anatomical indices, computed on the surfaces of each mesh. The basal plane is defined as the least-squares plane through the basal nodes.
\begin{itemize}
    \item Cavity volume: the volume enclosed by the endocardial surface, closed by a flat cap on the basal plane.
    \item Myocardial volume: the volume enclosed by the epicardial surface, closed in the same way, minus the cavity volume.
    \item Wall thickness: the distance from each endocardial node to the epicardium along the outward normal, averaged within each American Heart Association (AHA) segment and then over segments 1–16.
    \item Long-axis length: the distance from the basal plane to the apex, taken as the 99th percentile of the nodal distances from the plane to reduce the sensitivity to isolated nodes.
\end{itemize}

\subsubsection{Statistical shape modeling}\label{sec:met-ssm}
SSM \cite{cootes1992IVC, dryden2016SSM} is a technique used to create a mathematical description of geometric variability within a dataset of similar shapes. 
We build the SSM on $\nssm = 33$ of the 35 LV shapes described above, which are in point-to-point correspondence by construction; the remaining two are held out for testing.

Our SSM relies on the PCA, which provides a low-dimensional representation of shape variability. In particular, PCA identifies the mean shape of the training shapes and the modes of variation, i.e., the main directions that capture the largest amount of geometric variance. Before PCA, all $\nssm$ meshes are aligned to a common coordinate system using the Procrustes analysis \cite{gower1975GPCA}. This step removes global variations in translation, rotation, and uniform scaling, so that the PCA describes shape independently of size; size is reintroduced as a separate parameter when generating new shapes (see below).
The generic aligned shape $i$ is represented as a coordinate vector
\begin{equation*}
    \bm \omega_i = \transp{(x_{i1}, y_{i1}, z_{i1}, x_{i2}, y_{i2}, z_{i2}, \dots, x_{i\nhc}, y_{i\nhc}, z_{i\nhc})},
\end{equation*}
where $\nhc$ denotes the number of points per shape (corresponding to the coarse mesh). The aligned dataset is assembled into the shape matrix $\bm{\mathrm W}=[\bm \omega_1, \dots, \bm \omega_{\nssm}]$, where each column corresponds to an aligned shape vector.

The mean shape is computed as
\begin{equation*}
    \overline{\bm{\omega}}=\frac{1}{\nssm}\sum_{i=1}^{\nssm}\bm{\omega}_i,
\end{equation*}
and the covariance matrix is given by
\begin{equation*}
    \bm{\mathrm C} = \frac{1}{\nssm-1}\sum_{i=1}^{\nssm}(\bm \omega_i-\overline{\bm{\omega}})\transp{(\bm \omega_i-\overline{\bm{\omega}})}.
\end{equation*}

The covariance matrix is then decomposed using the eigendecomposition $\bm{\mathrm C} = \bm\Psi\bm\Lambda\transp{\bm\Psi}$, where the columns of $\bm\Psi$ are the eigenvectors $\bm\psi_i$ (modes of variation) and the diagonal entries $\lambda_1 \ge \lambda_2 \ge \dots$ of $\bm\Lambda$ are the corresponding eigenvalues, quantifying the variance captured by each mode.

\paragraph{Generation of synthetic shapes}
To generate new shapes consistent with the original database, we retain the $\nf-1$ most significant modes (or features), collected in $\bm\Psi_{\nf-1}$. The number of modes is typically chosen to cover a certain percentage of the total shape variance. In this work, we fix the threshold to 99\%. Since the Procrustes alignment removes size, the shape model is complemented by a scaling factor $s>0$ that restores the absolute dimensions of the geometry. Any new shape can then be defined as
\begin{equation*}
    \bm \omega(\param)=s\left(\overline{\bm{\omega}}+\bm\Psi_{\nf-1}\bm\xi\right),
    \qquad \param = \transp{(\transp{\bm\xi}, s)} \in \R^{\nf},
\end{equation*}
where $\bm\xi\in\R^{\nf-1}$ is a vector of shape coefficients whose components control the magnitude of deformation along each retained mode.

The parameter vectors $\param$ are generated using a scrambled Sobol sequence \cite{sobol1967USSR, sobol1993MMCE}, a quasi-random low-discrepancy sequence that provides a more uniform coverage of the parameter space than standard random sampling. Sobol points $\bm v \in [0,1)^{\nf}$ are mapped to the model parameters as follows. The first $\nf-1$ components are transformed into shape coefficients through the inverse cumulative distribution function $\Phi^{-1}$ of the standard normal distribution, $\xi_i = \sqrt{\lambda_i}\,\Phi^{-1}(v_i),$ $i=1,\dots,\nf-1$, consistent with the Gaussian assumption underlying PCA. The last component is mapped linearly to the scaling factor, $s = s_{\min} + v_{\nf}(s_{\max}-s_{\min})$, where $s_{\min}$ and $s_{\max}$ are the minimum and maximum scaling factors of the $\nssm$ training shapes. The same 25 PCA modes, explaining 99\% of the total shape variance, are used both for generating synthetic geometries and for projecting new shapes onto the SSM. 

We generate a scrambled Sobol sequence of $1024=2^{10}$ samples and retain the first $N_\mathrm{p}=200$ geometries to construct the dataset $\mathcal D_\Omega$. All generated meshes were valid and all corresponding EM simulations completed successfully, so no sample was discarded or replaced.

\paragraph{Choosing the held-out test geometries}
To select held-out test geometries representative of the cohort, we perform a leave-one-out analysis on the 35 original LV geometries. For each geometry, an SSM is built from the remaining 34, following the procedure described above, retaining all modes (100\% of the shape variance). The excluded geometry is then projected onto this SSM, and its Mahalanobis distance \cite{mahalanobis1936} from the mean shape is computed as the norm of its mode coefficients normalized by the standard deviation of the corresponding mode. The resulting distance, expressed in units of standard deviations, provides a measure of how typical each geometry is with respect to the cohort. The two geometries closest to the median of the distance distribution are selected as test cases, which turn out to be one male ($\testM$, Mahalanobis distance 7.02, 51st percentile) and one female ($\testF$, 6.78, 49th percentile) LV geometry. This strategy aims at evaluating the pipeline on typical cases, avoiding geometries too close to the mean shape while also excluding extreme outliers that may not be representative of the population. Note that sex is neither used as a selection criterion nor included as an input to the SSM or the surrogate.

\paragraph{Projection of new shapes}
Given a new shape, not included in the SSM training set, such as the two held-out test shapes of the original cohort, the corresponding parameters $\param$, i.e., the modes of the PCA plus the scaling factor, are retrieved by projecting it onto the SSM. A prerequisite is that the new shape is represented by a mesh with point-to-point correspondence with the SSM shapes. This can be obtained by following the same procedure described above, morphing the same template mesh, which is already satisfied by the two test shapes. The shape pose is then normalized following \cite{cootes1992IVC}, iteratively alternating a Procrustes alignment of the shape to the current model instance and a least-squares update of $\bm\xi$ until convergence; the scaling factor $s$ is obtained from the similarity transformation of the final alignment. To guarantee a statistically plausible result, $\bm\xi$ is finally rescaled, if needed, so that its squared Mahalanobis distance from the mean shape, $\textstyle\sum_{i=1}^{\nf-1} \xi_i^2/\lambda_i$, does not exceed the $99.9\%$ quantile of the $\chi^2$ distribution with $\nf-1$ degrees of freedom. For both test geometries, this constraint is inactive, as their projected coefficients already satisfy the Mahalanobis-distance criterion.

\subsection{\Surrogate}\label{sec:met-surrogate}
The \surrogate{} proposed in this work consists of an LSTM neural network to predict time-dependent scalar quantities and ROMs to efficiently reconstruct scalar and vector fields.
Let $\mathcal{D}_{\Omega}$ be the database of $\np$ LV geometries built with the SSM, and $\mathcal{P}\subset\R^{\nf}$ the space of geometric parameters $\param$, where $\nf$ is the number of PCA modes of variation retained in the SSM plus the scaling factor. For each geometry in $\mathcal{D}_{\Omega}$, we run the high-fidelity EM simulations described in Section \ref{sec:met-em} and extract hemodynamic outputs, displacement of myocardial tissue, and local activation time, which are collected in $\mathcal{Q}(\param)=\{\emo(t; \param), \displ(\bm x, t;\param), \tact(\bm x; \param)\}$, where $t\in[0,T]$ is discretized into $\nt$ time instants. The time interval corresponds to the final heartbeat of the high-fidelity simulations, with $\nt = 321$ instants, obtained by sampling the FOM solutions every \SI{2.5}{\milli\second}, i.e., every 25 time steps.

\subsubsection{Long short-term memory neural network for scalar outputs}
The hemodynamic outputs of the EM model are scalar time series that can be efficiently approximated using LSTM neural networks \cite{hochreiter1997NC, gers2000NC}. LSTMs belong to the class of recurrent neural networks (RNNs) \cite{rumelhart1986nature, elman1990CS}, which are specifically designed to model sequential data by maintaining a hidden state that evolves over time. By feeding information from previous time steps back into the network, RNNs can capture temporal dependencies and dynamic behaviors inherent in time-series data.
However, standard RNNs suffer from the vanishing-gradient problem, a phenomenon that occurs during training when gradients shrink as they are propagated backward through many time steps, reducing the network’s ability to capture long-term dependencies. LSTMs overcome this limitation by maintaining a cell state, a memory that carries information across time steps, and using a gated architecture to regulate how that information flows. The input, forget and output gates determine what information is added or removed from the cell state and how much of it contributes to the hidden state at each step, allowing the network to selectively retain relevant historical information while discarding irrelevant or redundant data. In this framework, the hidden state can be interpreted as a learned internal state of the circulation, which evolves over the heartbeat driven by the anatomy, so that the predictions at successive instants are coupled rather than computed independently.

From the set of EM outputs $\mathcal{Q}(\param_i)$ we extract the hemodynamic solutions $\emo(t^n;\param_i)\in\R^{20}$, for $n=1,\dots,\nt$ and $i=1,\dots,\np$. The LSTM learns a sequence-to-sequence map $\flstm$ that associates each input sequence with the corresponding hemodynamic trajectory,
\begin{equation*}
    \flstm: (t^n,\param) \mapsto \emo(t^n;\param).
\end{equation*}
The input sequence is built by concatenating, at each time step, the shape parameters $\param\in\R^{\nf}$, which are constant along the sequence, with the time $t^n$, resulting in $\nf+1$ input features per step. Each heartbeat is processed as a single sequence, with the hidden and cell states initialized to zero.

The network consists of a single unidirectional LSTM layer followed by a two-layer head applied independently at every time step: a fully connected layer with 256 units and a nonlinear activation, followed by a linear layer that maps to the 20 hemodynamic outputs. Inputs and outputs are standardized feature-wise, using the mean and standard deviation of the training set, and the predictions are mapped back to physical units after inference. The network is trained by minimizing a regression loss over all outputs and time steps with the AdamW optimizer and gradient clipping to a maximum norm of 1. The hidden dimension, activation function, dropout rate, loss function, learning rate, weight decay and batch size are selected by the hyperparameter search described in Section~\ref{sec:tuning}, and the selected values are reported in Table~\ref{tab:hyperparameters}.

In the offline phase, which consists only of the training described above, the LSTM learns the map $\flstm$; in the online phase, the hemodynamic trajectory for a new geometry $\widetilde\param$ is obtained with a single forward pass over the sequence $(t^n,\widetilde\param)$.

\subsubsection{Reduced order model for scalar and vector fields}\label{sec:rom}
To approximate the displacement and local activation time fields we employ ROMs \cite{hesthaven2016springer, quarteroni2015springer, hesthaven2018JCP}. The purpose of ROM is to efficiently approximate high-fidelity quantities by exploiting the inherent low-rank structure of the solution manifold and representing the solutions in a low-dimensional reduced basis. For clarity, we present the ROM pipeline for a generic parametric field $\bm\phi(t;\param)$,  which may be time‑dependent (e.g., $\displ$) or time‑independent (e.g., $\tact$). Time-independent fields are handled by the same formulation by simply dropping the dependence on $t$, which corresponds to setting $\nt = 1$.

The $\np=200$ high-fidelity simulations are computed on a detailed finite element mesh with $\nh=\num{130627}$ nodes over $\nt=321$ time steps. Direct snapshot storage and ROM construction would be computationally prohibitive in terms of both memory and runtime. Indeed, the displacement field alone would contain approximately \num{2.52e+10} entries, i.e., around \SI{202}{\giga\byte} in double precision. A matrix of this size exceeds the memory of standard computing nodes, which makes it impractical to store, decompose, or use for training. While the FOM requires high resolution to properly resolve the steep depolarization front for EP, the output fields targeted by the ROM are much smoother. We therefore restrict the high-fidelity solutions from the fine mesh onto the coarser one with $\nhc = \num{2748}$ nodes introduced in Table \ref{tab:mesh_detail}. This reduces the displacement snapshot matrix to approximately \num{5.29e+08} entries, while preserving the spatial features relevant to the LV motion and to the activation sequence. We apply the same restriction to the local activation time snapshots, even though their matrix, of size $\nh \times \np$ (about \num{2.61e+07} entries), would not strictly require it. In this way, a single framework handles all output fields, which are all defined on the same mesh.

The ROM pipeline is typically divided into two distinct, consecutive phases. In the following, $\bm\phi(t; \param)\in\R^{\nphi}$ denotes the restricted field, with $\nphi=3\nhc$ for displacement and $\nphi=\nhc$ for local activation time.
\begin{description}
    \item[Offline phase (training):] this is the computationally expensive stage, but must be performed only once. It includes:
    \begin{enumerate}
        \item Assemble high-fidelity snapshots $\bm\phi(t^n;\boldsymbol{\mu}_i)$ at discrete time instances $t^n$, $n=1,\dots,\nt$, and parameter samples $\bm{\mu}_i$, $i=1,\dots,\np$, into the snapshot matrix $\matsnap\in\mathbb{R}^{\nphi\times \ns}$, with $\ns=\np\cdot\nt$.
        \item Extract a reduced basis $\matpod=[\bm b_1, \dots, \bm b_N]\in\R^{\nphi\times N}$, with $N\ll\nphi$, using POD.
        \item Build a temporal-parametric regression model $\bm m:[0,T]\times\mathcal{P}\to\R^N$ that predicts the modal coefficients associated with the reduced basis at any time and parameter instance. 
    \end{enumerate}
    \item[Online phase:] given a new parameter $\widetilde\param\in\mathcal{P}$, the approximated ROM solution is defined as
    \begin{equation*}
        \widetilde{\bm\phi}(t;\widetilde\param) = \sum_{i=1}^N m_i(t,\widetilde\param)\bm b_i.
    \end{equation*}
\end{description}

The snapshot matrix $\matsnap$ is organized such that each column corresponds to a snapshot at a specific time and parameter instance:
\begin{equation*}
    \matsnap = \begin{bmatrix}
        \phi_1(t^1; \param_1) & \dots & \phi_1(t^{\nt}; \param_1) & \dots & \phi_1(t^1; \param_{\np}) & \dots & \phi_1(t^{\nt}; \param_{\np})\\
        \phi_2(t^1; \param_1) & \dots & \phi_2(t^{\nt}; \param_1) & \dots & \phi_2(t^1; \param_{\np}) & \dots & \phi_2(t^{\nt}; \param_{\np})\\
        \vdots & \ddots & \vdots & \ddots & \vdots  & \ddots & \vdots \\
        \phi_{\nphi}(t^1; \param_1) & \dots & \phi_{\nphi}(t^{\nt}; \param_1) & \dots & \phi_{\nphi}(t^1; \param_{\np}) & \dots & \phi_{\nphi}(t^{\nt}; \param_{\np})\\
    \end{bmatrix}.
\end{equation*}
Thus, the first $\nt$ columns correspond to snapshots for parameter $\param_1$, the next $\nt$ columns to $\param_2$, and so on for all parameters.

To build a reduced basis space, we apply POD \cite{atwell2001MCM, kunisch2002JNA}. POD identifies the most energetic and representative structures in $\matsnap$ and yields an optimal low-dimensional basis in the least-squares sense. This is achieved by computing the singular value decomposition (SVD)
\begin{equation*}
    \matsnap = \bm{\mathrm U}\bm\Sigma\transp{\bm{\mathrm V}},
\end{equation*}
where $\bm{\mathrm U}\in\R^{\nphi\times\nphi}$ and $\bm{\mathrm V}\in\R^{\ns\times\ns}$ contain the left and right singular vectors, respectively, while the diagonal matrix $\bm\Sigma\in\R^{\nphi\times\ns}$ collects the singular values $\sigma_i$, with $\sigma_1\ge\sigma_2\ge\dots\ge\sigma_{r}$ and $r=\min\{\nphi,\ns\}$.

The reduced basis space $\matpod$ is constructed by retaining the first $N$ left singular vectors from the matrix $\bm{\mathrm U}$. A common strategy for choosing $N$ is to retain a sufficient number of modes to capture a high percentage of the cumulative energy
\begin{equation*}
    \frac{\sum_{i=1}^N\sigma_i^2}{\sum_{i=1}^{r}\sigma_i^2}\ge \varepsilon,
\end{equation*}
where $\varepsilon$ is a target energy level, ensuring that the dominant system dynamics are accurately captured. We retain the minimum between 50 modes and the number of modes required to capture 99.99\% of the energy.

The prediction of modal coefficients is commonly achieved through regression or interpolation models. The targets for the regression model are obtained by projecting each snapshot onto the reduced basis, $\boldsymbol{c}(t^n; \boldsymbol{\mu}_i) = \transp{\matpod} \boldsymbol{\phi}(t^n; \boldsymbol{\mu}_i)$, so that each column of $\matsnap$ provides one training pair:
\begin{equation*}
    (t^n, \param_i) \mapsto \boldsymbol{c}(t^n; \param_i),
\end{equation*}
i.e., $\ns$ pairs.
In this work, we adopt a ResFC. Residual networks \cite{he2016ieee} extend standard feedforward networks by adding skip connections, which sum the input of a group of layers to its output. In this way, each group of layers, called a residual block, only needs to learn a correction to its input rather than a completely new representation. This simplifies the training of deeper networks, as gradients can propagate directly through the skip connections, mitigating the vanishing-gradient problem that affects deep feedforward architectures. We refer to \cite{he2016ieee, goodfellow2016DL} for further details.

In our network, an input layer first maps the time and the shape parameters (shape parameters only for $\tact$) to a hidden space, which is then processed by a sequence of residual blocks. Each block consists of two fully connected layers with a nonlinear activation function, optionally combined with layer normalization \cite{ba2016AX} and dropout \cite{srivastava2014JMLR}, and a skip connection that adds the block input to its output. A final linear layer maps the last hidden state to the POD coefficients at the given time, from which the field is reconstructed using the reduced basis.

Algorithm \ref{alg:pipeline} summarizes the workflow used to build the \surrogate, from the generation of mesh database to the approximation of solutions for new LV geometries. 

\begin{algorithm}[h!]
\caption{Complete pipeline of the \surrogate}
\label{alg:pipeline}
\DontPrintSemicolon
\SetAlgoHangIndent{\algtri}
\KwRequired{A set of LV meshes $\{\widehat{\Omega}^i_h\}_{i=1}^{\nssm}$ in point-to-point correspondence; a time interval $[0,T]$.}\;
\KwEnsured{Surrogate models of $\emo$, $\displ$ and $\tact$, and their predictions for a new anatomy.}\;
\KwProc{}\;
\Indp
\textbf{Step 1:} Build the SSM from $\{\widehat{\Omega}^i_h\}$, represented as nodal coordinate vectors $\bm\omega_i \in \mathbb{R}^{3\nhc}$.\;
\Indp
\algsub Align the shapes by Procrustes analysis and compute the mean shape $\overline{\bm\omega}$.\;
\algsub Retain the $\nf-1$ most significant PCA modes $\bm\Psi_{\nf-1}$.\;
\algsub Define the parametrized shape $\bm\omega(\param)=s\left(\overline{\bm\omega}+\bm\Psi_{\nf-1}\bm\xi\right)$, with $\param = \transp{(\transp{\bm\xi}, s)}$ and scaling factor $s$.\;
\algsub Generate the meshes $\mathcal{D}_\Omega=\{\Omega_h(\param_i)\}_{i=1}^{\np}$ via Sobol sampling of the parameter space.\;
\Indm
\vspace{0.1cm}
\textbf{Step 2:} Run EM simulations on each $\Omega_h(\param_i)$ over five beats and extract the last one, $[0,T]$, at $\nt$ instants $t^n$.\;
\Indp
\algsub Hemodynamic outputs $\emo(t^n;\param_i)$.\;
\algsub Displacement $\displ(\bm x_j, t^n;\param_i)$ and local activation time $\tact(\bm x_j;\param_i)$, $j=1,\dots,\nh$.\;
\Indm
\vspace{0.1cm}
\textbf{Step 3a:} Train an LSTM network for $\emo$.\;
\Indp
\algsub Build the input sequences $(t^n,\param_i)$ and the target trajectories $\emo(t^n;\param_i)$, $n=1,\dots,\nt$.\;
\algsub Train the sequence-to-sequence map $\flstm:(t^n,\param)\mapsto\emo(t^n;\param)$.\;
\Indm
\vspace{0.1cm}
\textbf{Step 3b:} Train a ROM for $\displ$ and $\tact$.\;
\Indp
\algsub Restrict the snapshots to the coarse mesh and assemble the snapshot matrices $\matsnap_{\displ}$ and $\matsnap_{\tact}$.\;
\algsub Extract the POD bases $\matpod_{\displ}$ and $\matpod_{\tact}$ via SVD.\;
\algsub Learn the regression maps $\bm{m}_{\displ}(t,\param)$ and $\bm{m}_{\tact}(\param)$ of the POD coefficients $\mathbf{c} = \transp{\matpod}\bm\phi$.\;
\Indm
\vspace{0.1cm}
\textbf{Step 4:} Project a new mesh $\widetilde\Omega_h$ onto the SSM to obtain $\widetilde\param$.\;
\Indm
\vspace{0.2cm}
\KwResult{Approximate solutions for $\widetilde{\param}$, for $n=1,\dots,\nt$ ($\mathrm{Interp}$ linear interpolation coarse-to-fine):}
\Indp\Indp
\algsub Hemodynamic outputs $\emoapprox = \flstm(t^n,\widetilde{\param})$.\;
\algsub Displacement field $\displapprox=\mathrm{Interp}\big(\matpod_{\displ}\bm{m}_{\displ}(t^n,\widetilde{\param})\big)$.\;
\algsub Local activation time $\tactapprox=\mathrm{Interp}\big(\matpod_{\tact}\bm{m}_{\tact}(\widetilde{\param})\big)$.\;
\Indm\Indm
\end{algorithm}

\subsection{Hyperparameter search}\label{sec:tuning}
The 200 synthetic geometries are split into a training set of 180 shapes and a test set of 20 shapes, selected randomly and kept fixed throughout the study. All splits, including the cross-validation folds below, are performed by geometry, so that all time steps of a shape belong to the same subset and no information leaks through the time input.
The hyperparameters of the three networks are optimized with the Optuna framework~\cite{optuna2019} using the tree-structured Parzen estimator sampler and 100 trials per network. 
In each trial, the model is trained on each of the five cross-validation folds, which are the same for all trials, with early stopping based on its own validation loss. Since the search space includes different loss functions and output scalings, whose loss values are not on a common scale, the trials are ranked with a metric computed on the validation predictions mapped back to physical units and averaged over the five folds. For the LSTM, this metric is the nRMSE, averaged over the 20 hemodynamic outputs and the validation geometries. For the ResFC networks, it is computed on the fields reconstructed from the predicted POD coefficients and defined as
\begin{equation*}
  \mathcal{J} = \operatorname*{mean}_{i}\, \mathrm{RMSE}(\boldsymbol{\mu}_i) + 0.1\, \mathrm{P}_{90,i}\, L_\infty(\boldsymbol{\mu}_i),
\end{equation*}
where the mean and the 90th percentile are taken over the validation geometries. The second term penalizes large pointwise errors, while the percentile prevents a single outlier geometry from dominating the score. The configuration with the lowest mean score across the folds is selected.

During the search, the networks are trained for at most 5000 epochs, with an early-stopping patience of 350 epochs for the LSTM and 30 for the ResFC networks. For the ResFC networks, the learning rate is halved whenever the monitored loss (the validation loss during the search, the training loss in the final training) does not improve for 15 consecutive epochs, down to a minimum of \num{1e-6}, while the LSTM is trained with a constant learning rate.
The final model is then retrained on the full synthetic training set for a fixed number of epochs, equal to the average best epoch across the five folds: 1893 for the LSTM, 224 for the displacement and 123 for the local activation time. This retraining is repeated with 10 random seeds, which affect the weight initialization, the order of the mini-batches and the dropout masks, while the training and test sets are kept unchanged. The POD bases and all scaling parameters are computed exclusively from the training geometries, so that the test geometries are never used for model training, hyperparameter optimization, or preprocessing. For the final assessment on the held-out test geometries (Section \ref{sec:res-surrogate-heldout}), the selected models are retrained on all 200 synthetic geometries for the same number of epochs with a single seed, given the low sensitivity to the seed observed in Section \ref{sec:res-surrogate-synthetic}, with POD bases and scaling parameters recomputed on the full dataset.

Inputs and outputs are rescaled before training. The inputs, namely time and shape parameters, are standardized for the LSTM and min-max scaled to $[0,1]$ for the ResFC networks. For the outputs, two scaling strategies are considered. The standard scaling normalizes each output component independently to zero mean and unit variance, which is appropriate for the hemodynamic outputs because they have different physical units and magnitudes. For the POD coefficients, we additionally consider a global scaling, in which each coefficient is centered using its own mean but all coefficients are divided by the largest standard deviation. This preserves the relative magnitude of the POD modes, so that dominant modes retain a larger influence during training, while less energetic modes receive proportionally less emphasis. Table~\ref{tab:hyperparameters} summarizes the search space and the selected configuration of each network.

\begin{table}[h!]
    \centering
    \small
    \begin{NiceTabular}{lccccc}[cell-space-limits=2pt]
    \CodeBefore
      \columncolor{tabshade}{2-3}
    \Body
    \toprule
    \Block{2-1}{\textbf{Hyperparameter}} & \Block{1-2}{\textbf{Search space}} & & \Block{1-3}{\textbf{Selected}} & & \\
      & \bf LSTM & \bf ResFC & $\bm h$ & $\displ$ & $\boldsymbol\tact$ \\
    \midrule
    Hidden dimension       & \{256, 512, 1024\}   & \{64, 128, 256, 512\} & 1024 & 512  & 512  \\ \faintcline{1-6}
    Layers / blocks        & \{1, 2\}             & \{2, 3, 4\}           & 1    & 3    & 2    \\ \faintcline{1-6}
    Activation             & \Block{}{LeakyReLU, GELU,\\ SiLU, ELU} & SiLU, GELU, Mish & SiLU & SiLU & SiLU \\ \faintcline{1-6}
    Normalization          & --                   & none, layer           & --   & none & none \\ \faintcline{1-6}
    Dropout                & \{0, 0.025, $\dots$, 0.1\} & \{0, 0.05, 0.1, 0.2\} & 0 & 0.05 & 0.05 \\
    \hline
    Output scaling         & standard                   & standard, global      & standard   & global & global \\ \faintcline{1-6}
    Loss function          & MSE, RMSE            & Huber \cite{huber1964AMS}, MSE            & MSE  & MSE  & Huber \\ \faintcline{1-6}
    Huber $\delta$         & --                   & $[0.05, 1]$     & --   & --   & 0.05  \\ 
    \hline
    Learning rate          & $[\num{5e-5}, \num{1e-3}]$ & $[\num{1e-4}, \num{3e-3}]$ & \num{2.10e-4} & \num{5.96e-4} & \num{1.40e-3} \\ \faintcline{1-6}
    Weight decay           & $[\num{1e-6}, \num{1e-2}]$ & $[\num{1e-6}, \num{1e-2}]$ & \num{6.22e-6} & \num{1.94e-6} & \num{3.59e-5} \\ \faintcline{1-6}
    Batch size             & \{4, 8, 16\}         & \Block{}{\{256, 512, 1024\} ($\displ$)\\ \{8, 16, 32, 64\} ($\tact$)} & 4 & 256 & 8 \\ 
    \hline
    Optimizer              & AdamW & AdamW &&&\\
    LR scheduler           & -- & Reduce‑on‑Plateau &&&\\
    Input scaling          & standard & minmax &&&\\
    \bottomrule
    \end{NiceTabular}
    \caption{Hyperparameter search space and selected configuration of the LSTM for the hemodynamic outputs $\emo$ and of the ResFC networks for the displacement $\displ$ and the local activation time $\tact$. Continuous hyperparameters (square brackets) are sampled on a logarithmic scale. The settings in the last block are fixed and not tuned.}
    \label{tab:hyperparameters}
\end{table}

\subsection{Error metrics}
\paragraph{Hemodynamic outputs}
For a test geometry $\param_i$, let $h_k(t^n;\param_i)$ and $\widetilde h_k(t^n;\param_i)$ denote the $k$-th component of the reference and predicted hemodynamic vectors, $k=1,\dots,20$. For each output, we compute the root mean squared error over the heartbeat and its normalized version,
\begin{align*}
    \mathrm{RMSE}_k(\param_i) &= \sqrt{\frac{1}{N_t}\sum_{n=1}^{N_t}
        \big(h_k(t^n;\param_i)-\widetilde h_k(t^n;\param_i)\big)^2},\\
    \mathrm{nRMSE}_k(\param_i) &= 100\,\frac{\mathrm{RMSE}_k(\param_i)}
        {\max_n h_k(t^n;\param_i)-\min_n h_k(t^n;\param_i)},
\end{align*}
where the normalization by the range of the reference signal allows comparing outputs with different units and magnitudes. In addition, the LV biomarkers EDV, SV, EF, EDP, PSP and SW are computed from both the reference and the predicted LV PV loops. For each biomarker $q$, we report the absolute error $\eabs(q)=|q-\widetilde q|$ and the relative error $\erel = 100\eabs/|q|$; for the EF, which is itself a percentage, the absolute error is expressed in percentage points.

\paragraph{Displacement and local activation time fields}
The field errors are computed on the nodes of the coarse mesh for Section \ref{sec:res-surrogate-synthetic} and of the fine mesh for Section \ref{sec:res-surrogate-heldout}. We present them for the displacement; the local activation time is treated in the same way, with $N_t=1$ and the Euclidean norm replaced by the absolute value. For a test geometry $\param_i$, let
\begin{equation*}
    \varepsilon_j^n(\param_i) = \big\|\displ(\bm x_j,t^n;\param_i)-\widetilde{\displ}(\bm x_j,t^n;\param_i)\big\|_2,
    \qquad j=1,\dots,\nhc,\; n=1,\dots,N_t,
\end{equation*}
be the pointwise error magnitude. We consider three metrics over space and time: the RMSE, which measures the average error; the $\linf$ error, which measures the maximum pointwise error; and the relative $\ldue$ error, which measures the overall error relative to the magnitude of the reference solution,
\begin{align*}
    \mathrm{RMSE}(\param_i) &= \sqrt{\frac{1}{N_t\,\nhc}\sum_{n=1}^{N_t}\sum_{j=1}^{\nhc}\varepsilon_j^n(\param_i)^2}, \\
    \linf(\param_i) &= \max_{n,j}\, \varepsilon_j^n(\param_i), \\
    \lduerel(\param_i) &= 100\,\sqrt{\frac{\sum_{n=1}^{N_t}\sum_{j=1}^{\nhc} \varepsilon_j^n(\param_i)^2}{\sum_{n=1}^{N_t}\sum_{j=1}^{\nhc}\big\|\displ(\bm x_j,t^n;\param_i)\big\|_2^2}},
\end{align*}
with $\nhc$ replaced by $\nh$ on the fine mesh.
These metrics are computed as unweighted sums over the mesh nodes, i.e., they are discrete $\ell^2$-type norms; since both meshes are nearly uniform, they closely approximate the corresponding volume-weighted norms, such as the one used for the RMS displacement in Figure~\ref{fig:all_pv-loops}.
The relative error is defined over the whole space--time trajectory rather than at each time step, since the displacement is close to zero at the beginning of the heartbeat, where a time-wise normalization would be ill-conditioned. To analyze how the error evolves during the heartbeat, we also consider the time-resolved maximum error $\textstyle\linf(t^n;\param_i) = \max_j \varepsilon_j^n(\param_i)$.

The same metrics are used to quantify the POD projection error, replacing $\widetilde{\displ}$ with the projection of the reference solution onto the reduced basis, $\mathbf{B}\mathbf{B}^\top \displ$, and to compare the solutions on the two real test geometries in Section \ref{sec:res-surrogate-heldout}. For the latter, errors are normalized by the reference solution when computing the geometric (SSM vs.\ reference) and total (surrogate vs.\ reference) errors, and by the SSM solution when computing the surrogate error (surrogate vs.\ SSM). For the synthetic test set, each metric is summarized by its mean and 95th percentile over all seed--geometry pairs, and by the seed range, i.e., the minimum and maximum, over the 10 seeds, of the mean error across the test geometries.

\subsection{Global sensitivity analysis}\label{sec:met-gsa}
We perform a variance-based GSA \cite{saltelli2002, saltelli2008} to identify which geometric parameters $\param$ most influence the six LV biomarkers, the MAPSE and the TAT. For each output $y$, the first-order Sobol index $S_{1,i}$ measures the fraction of the variance of $y$ explained by the parameter $\mu_i$ alone, while the total-order index $S_{T,i}$ also includes its interactions with the other parameters. The indices are estimated with the Saltelli scheme, based on Sobol sequences, from $N = 2^{12}$ base samples, which requires $N(D+2)$ model evaluations for $D$ parameters, and computed with the SALib library \cite{herman2017salib, iwanaga2022salib}. The parameters are sampled from the same distributions used to generate the synthetic cohort (Section \ref{sec:met-ssm}), and the scaling factor $s$ from a uniform distribution over its range in the cohort.

All outputs are evaluated with the surrogate models. The LV biomarkers are computed from the PV loop predicted by the LSTM network, and the MAPSE and TAT with the ROM. We perform two analyses: one with all $D = 26$ parameters varying, and one with $s$ fixed at the cohort mean ($D = 25$), to isolate the effect of the shape. In the latter case, we also quantify the direction of each effect by fitting a linear model of each output on the standardized SSM coefficients, and report the change of the output per one-standard-deviation increase of each mode, in percent of its mean. Finally, to relate the results to clinically measurable quantities, we fit linear regressions of the outputs of the 200 FOM simulations on the LV anatomical indices introduced in Section \ref{sec:res-ssm}, and assess them through the cross-validated coefficient of determination $R^2$ with ten folds.

\bibliographystyle{ieeetr}
\bibliography{biblio}

\end{document}